\documentclass[a4paper,reqno,oneside,11pt]{amsart}

\usepackage[normalem]{ulem}

\usepackage[utf8]{inputenc}
\usepackage[T1]{fontenc}

\usepackage[sb]{libertinus}
\usepackage{csquotes,microtype}
\usepackage{xcolor}

\usepackage[british]{babel}

\usepackage[a4paper,total={16cm, 25cm}]{geometry}
\usepackage{amssymb,amsmath,amsthm}
\usepackage{enumitem}
\usepackage{comment}

\usepackage{nicematrix}

\usepackage{dsfont}
\usepackage[overload]{empheq}
\usepackage{cases}

\makeatletter
\renewcommand{\subsection}{%
  \@startsection{subsection}{2}{\z@}%
    {-2.5ex\@plus -1ex\@minus -.2ex}%
    {1.5ex\@plus .2ex}%
    {\normalfont\bfseries\centering}}
\makeatother

\usepackage[hyperindex]{hyperref}
\usepackage[capitalize, nameinlink]{cleveref}
\crefdefaultlabelformat{#2\textbf{#1}#3}
\crefname{defi}{\textbf{Definition}}{\textbf{Definitions}}
\crefname{prop}{\textbf{Proposition}}{\textbf{Propositions}}
\crefname{thm}{\textbf{Theorem}}{\textbf{Theorems}}
\crefname{cor}{\textbf{Corollary}}{\textbf{Corollaries}}
\crefname{lem}{\textbf{Lemma}}{\textbf{Lemmas}}
\crefname{expl}{\textbf{Example}}{\textbf{Examples}}
\crefname{expls}{\textbf{Examples}}{\textbf{Examples}}
\crefname{rmk}{\textbf{Remark}}{\textbf{Remarks}}

\newtheorem{defi}{Definition}[section]

\newtheorem{thm}[defi]{Theorem}
\newtheorem{lem}[defi]{Lemma}

\newtheorem{conj}[defi]{Conjecture}
\theoremstyle{definition}

\newtheorem{rmk}[defi]{Remark}

\newcommand{\1}{\mathds{1}}
\newcommand{\Lrm}{\mathrm{L}}

\newcommand{\R}{\mathbb{R}}
\newcommand{\Rp}{\mathbb{R}_{+}}

\newcommand{\eps}{\varepsilon}
\def\Pc{\mathcal{P}}

\usepackage{amsaddr}

\usepackage{xargs}
\usepackage[dvipsnames]{xcolor}
\usepackage[colorinlistoftodos]{todonotes}
\newcommandx{\info}[2][1=]{\todo[linecolor=blue,backgroundcolor=blue!25,bordercolor=blue,#1]{#2}}
\newcommandx{\infogreen}[2][1=]{\todo[linecolor=OliveGreen,backgroundcolor=OliveGreen!25,bordercolor=OliveGreen,#1]{#2}}
\newcommandx{\attention}[2][1=]{\todo[linecolor=red,backgroundcolor=red!25,bordercolor=red,#1]{#2}}

\counterwithin{figure}{section}
\numberwithin{equation}{section}
\usepackage[style=alphabetic,sorting=nyt,date=year,url=false,maxalphanames=5,maxnames=5,giveninits=true,isbn=false,eprint=false,backref=true]{biblatex}
\DefineBibliographyStrings{english}{%
  backrefpage  = {p.}, 
  backrefpages = {p.}, 
}
\begin{document}

\title{Concentration and oscillations in an irreversible Lifshitz-Slyozov model}

\author{Fernando da Costa} \address{Departamento de Ci\^encias e Tecnologia, Universidade Aberta, Lisboa, Portugal, and 
 Center for Mathematical Studies, Faculdade de Ci\^encias, Universidade de Lisboa, Portugal, and Centro de An\'alise Matem\'atica, Geometria e Sistemas Din\^amicos, Departamento de Matem\'atica, Instituto Superior T\'ecnico, Universidade de Lisboa,  Portugal} 
\author{Simon Loin$^{\ast}$} \address{LAMFA, Universit\'e de Picardie Jules Verne, CNRS, Amiens, France}
\email{fernando.costa@uab.pt, simon.loin@u-picardie.fr}
\date{\today}
\thanks{$^\ast$Corresponding author.}

\begin{abstract}
We study the long-time behaviour of an irreversible Lifshitz-Slyozov system describing the dynamics of aggregates coupled to a population of monomers. The model can also be interpreted as a scaling limit of a modified Becker-Döring system. Motivated by applications to the polymerisation of biomolecules, such as fibrin clot formation, we consider systems in which monomers are  continuously produced, and aggregates undergo irreversible fragmentation. \\
We identify several qualitatively different dynamical regimes depending on the aggregation and fragmentation rates and on the monomer injection rate. In some cases, the aggregate distribution concentrates towards a single size, while in others it undergoes a shift and dilation of its initial profile. In the latter case, sufficiently low injection rates can lead to damped oscillations. In both cases, a sufficiently large injection rate can lead to a transition between qualitatively different long-time behaviours. We establish these behaviours for several classes of coefficients and provide numerical evidence for their persistence in more general settings.
\end{abstract}


\maketitle


\section{Introduction}

The Lifshitz-Slyozov system \cite{lifshitz_slyozov_1961} describes the temporal evolution of a mixture of monomers and aggregates, in which individual monomers can attach to or detach from already existing aggregates. The aggregate distribution follows a transport equation with respect to a size variable, whose transport rates are coupled to the dynamics of monomers through a mass conservation relation.

The mathematical literature for the Lifshitz-Slyozov model is well established. Concerning density solutions, existence and uniqueness of mild solutions for Lipschitz rate functions were established in \cite{collet_goudon_solutions_2000}, whereas existence and uniqueness of weak solutions for rates that need not be regular at the origin were provided in \cite{laurencot_weak_2001,calvo_hingant_yvinec_initial-boundary_2021}. Measured valued solutions were considered in \cite{collet_goudon_solutions_2000,niethammer_pego_initial-value_2000,niethammer_pego_well-posedness_2005}.

However, the long-time behaviour and the dynamical behaviour are still not fully understood. It was first analysed on a simplified Lifshitz-Slyozov equation in \cite{carr_penrose_asymptotic_1998}, and subsequently for the Lifshitz-Slyozov equation itself in \cite{collet_goudon_solutions_2000,collet_goudon_vasseur_remarks_2002,calvo_hingant_yvinec_long-time_2024}. The asymptotic behaviour for the original coefficients $a(x)=x^{1/3}$ and $b(x)=1$ was studied in \cite{niethammer_pego_lsw-model:LS_2001}, as well as in \cite{niethammer_pego_non-self-similar_LSW_1999,niethammer_velazquez_convergence_LSW_2006} following Wagner consideration that the volume fraction is conserved. Numerical simulations also provide further insights into the asymptotic behaviour; we mention some contributions along these lines \cite{filbet_laurencot_numerical_2003,carrillo_goudon_numerical_2004,goudon_lagoutiere_tine_simulations_2013}.

The connection between the Becker-Döring equations and the Lifshitz-Slyozov system has been investigated, and mathematical justifications of such connection can be found in \cite{penrose_becker-doring_1997,collet_goudon_poupaud_beker-doring_2002,laurencot_mischler_becker-doring_2002,niethammer_evolution_2003,niethammer_macroscopic_2004,schlichting_macroscopic_2019,conlon_schlichting_non-local-FP_BD_2019}; we note that the results inside those articles can be understood as existence proofs. We also mention \cite{deschamps_hingant_yvinec_BDtoLS_nucleation_2017}, in which the authors derive a different boundary condition for the Lifshitz-Slyozov equation through a scaling limit of the Becker-Döring equations.

Several variants and extensions of the Lifshitz-Slyozov model have been studied in the literature. The Lifshitz-Slyozov-Wagner model, which we briefly mentioned above, has been considered, for instance, in \cite{laurencot_lifshitz-slyozov-wagner_2002,niethammer_pego_initial-value_2000,niethammer_pego_well-posedness_2005,lauretano_spigler_relation-LS-LSW_2021}. Diffusive versions of the model have also been investigated in \cite{hariz_collet_modified_1999,goudon_monasse_fokker-planck_2020,conlon_diffusive_2010,stoltz_terrier_mathematical_2019,velazquez_beckerdoring_LS_1998}. More recently, a variant of the Lifshitz-Slyozov model and its diffusive counterpart, was studied in \cite{meyer_ribot_yvinec_LS_2024}. We also mention the work \cite{calvo_doumic_perthame_long-time_2018} on polymerisation models.

In this work, we investigate the long-time behaviour of an irreversible Lifshitz-Slyozov system. The model can also be interpreted as a scaling limit of the modified Becker-Döring system introduced in \cite{loin_beckerdoring_2026}. We have in mind specific applications to biology, namely the polymerisation of biomolecules such as fibrin clots formation. It is thus natural to consider open systems in which monomers arise from a reaction cascades (\emph{e.g.} fibrinogen conversion to fibrin protein), and a fragmentation process undergoes an irreversible process such as fibrin digestion by plasmin \cite{longstaff_basic_2015}. In our variant of Lifshitz-Slyozov equations, we consider a model where injection of monomers is constant, which may represent synthesis of fibrin monomer, and the detached monomer from fragmentation is not able to go through the coagulation process again. The resulting system reads
\begin{subnumcases}{\label{eq: system}} 
    \partial_t f(t,x) + \partial_x((a(x)c(t)-b(x))f(t,x)) = 0, & $t>0$, \, $x>0$, \label{eq: system edp}\\
    \displaystyle c'(t) = \lambda - c(t)\int_0^\infty a(x)f(t,x)dx, & $t>0$, \label{eq: system edo}
\end{subnumcases}
subject to the initial condition
\begin{equation}
    f(0,x) = f^{\rm in}(x), \, x\in (0,+\infty) \text{ and } c(0) = c^{\rm in} \in \Rp,
    \label{eq: system initial data}
\end{equation}
and the boundary condition 
\begin{equation}
    \lim_{x\to 0^+} (a(x)c(t)-b(x))f(t,x) = 0, \,\, t>0,
    \label{eq: system boundary condition}
\end{equation}
whenever $\displaystyle c(t)> \lim_{x\to 0^+} \frac{b(x)}{a(x)}$. Here $f(t,x)$ is a non-negative distribution of fibrin aggregates according to their sizes $x$ and time $t$, $c(t)$ is the fibrin monomer concentration. The kinetic rates $a(x)$ and $b(x)$ determine how fast do polymerisation and depolymerisation reactions take place.

In the following, the kinetic rates will always satisfy standard hypotheses, namely
\begin{enumerate}[label=(H\arabic*)]
    \item $a, b \in \mathcal{C}^0([0,\infty))\cap\mathcal{C}^1((0,\infty))$,
    \item $a'$ and $b'$ are bounded on $(1,\infty)$,
    \item $a(x)>0$ for all $x>0$, and $\displaystyle \frac{1}{a} \in \Lrm^1(0,1)$ or $a \in \mathcal{C}^1([0,\infty))$,
    \item $(b/a)' \in  \Lrm^1(0,1)$,
\end{enumerate} 
which, in particular, ensures the existence of a positive constant $K$ such that 
\[ a(x) + b(x) \leq K(1+x). \]
Moreover, we restrict the choice of initial data to 
\[ f^{\rm in} \in \Lrm^1((0,\infty),(1+x)dx), \, c^{\rm in} \in \Rp. \]
Recall that the existence of solution to Lifshitz-Slyozov system is not guaranteed for rates exhibiting strictly super-linear growth \cite{collet_goudon_solutions_2000}. In this work, we do not prove existence and uniqueness of \eqref{eq: system}-\eqref{eq: system initial data}, however, according to the literature, all previous hypotheses should ensure existence and uniqueness of a weak solution.

The goal of this work is to highlight the different types of behaviour that arise depending on $a(x)$, $b(x)$, and $\lambda$, and, in some cases, on the initial data $(f^{\rm in},c^{\rm in})$. We emphasize that the asymptotic behaviour is mainly determined by two features: the monotonicity of
\begin{equation}
    \phi(x) := \frac{b(x)}{a(x)},
    \label{eq: def phi}
\end{equation}
and the existence or non-existence of solutions to
\begin{equation}
    b(x) = \lambda.
    \label{eq: b(x)=lbd}
\end{equation}

\textbf{Outline, contributions, and open questions.}

Each section is divided into subsections, each of which focuses on a specific pair of coefficients $a(x)$ and $b(x)$. The main result is stated at the beginning of each subsection. This general structure is due to the way we approach the proofs which, essentially,  consist in the following partial decoupling of the system \eqref{eq: system}: we obtain an expression (or a bond) for the integral of $f$ in equation \eqref{eq: system edo} in terms of $c(t)$, then the equation (or inequality) for $c(t)$ becomes closed, i.e. independent of $f$, and can be studied to extract information about $c(t)$ that is then used in the study of \eqref{eq: system edp}, which is done recurring to appropriate tools from PDEs (method of characteristics) or dynamical systems (Lyapunov functions, invariance principles) and allowing us to prove the long-time behaviour of the solutions of \eqref{eq: system} with the corresponding initial and (when needed) boundary conditions. So, the examples that we explore in the different subsections correspond to cases in which this strategy can be implemented. The consistent behaviour of similar cases within each subsection suggest that the behaviour is robust in each class, and not a special feature of the particular examples being considered, although a general approach valid for cases where the partial decoupling described above is not possible still eludes us.

In Section \ref{secI: concentration}, we consider three pairs of coefficients $a(x)$ and $b(x)$ for which $\phi$ is increasing. We prove that, in each case, the distribution concentrates asymptotically into a Dirac mass. Furthermore, in each case, \eqref{eq: b(x)=lbd} admits a unique solution, and the location of the limiting Dirac mass is precisely given by this solution. Such concentration behaviour is well known in the Lifshitz-Slyozov literature; we refer to \cite{calvo_hingant_yvinec_long-time_2024,calvo_doumic_perthame_long-time_2018,collet_goudon_vasseur_remarks_2002}. \\
More generally, for power-law coefficients $a(x)=x^\alpha$ and $b(x)=x^\beta$, with $\alpha<\beta$ so that $\phi$ has the required monotonicity, we expect the same concentration phenomenon to occur. However, at present, this is supported only by numerical evidence.

In Section \ref{secII: shift}, we consider two pairs of coefficients $a(x)$ and $b(x)$ for which $\phi$ is constant. In both cases, we show that the dynamics reduce to a shift and dilation of the initial distribution. Moreover, when the monomer injection rate is sufficiently small, the system exhibits damped oscillations. To the best of our knowledge, such oscillatory behaviour has not previously been reported in the Lifshitz-Slyozov literature or in its variants. \\
More generally, we expect this dynamical behaviour to persist for Lipschitz coefficients satisfying $\phi=\mathrm{const.}$ and $a(0)=b(0)=0$. We further conjecture that, in this setting, there is always a critical value of $\lambda$ above which the oscillations disappear.

In Section \ref{secIII: b vs lambda}, we investigate several examples in which the equation \eqref{eq: b(x)=lbd} has no solution. When $\phi$ is increasing, we have shown that the distribution concentrates at the unique solution of this equation. It is therefore natural to ask how the asymptotic behaviour changes when such a solution does not exist. We address this question through two examples, presented in Sections \ref{sec: change behaviour concentration b bounded above} and \ref{sec: change behaviour concentration b bounded below}, and show that the absence of a solution to \eqref{eq: b(x)=lbd} can lead to a radical change in the asymptotic behaviour. \\
We observe a similar phenomenon in the case where $\phi$ is constant. In Section \ref{sec: change behaviour concnetration shift}, we show, for a specific example, that the system exhibits the same behaviour as in Section \ref{secII: shift} for small values of $\lambda$, while for large $\lambda$, so that \eqref{eq: b(x)=lbd} has no solution, the asymptotic behaviour changes drastically. As in Section \ref{secII: shift}, we expect these conclusions to extend to Lipschitz coefficients satisfying $\phi=\mathrm{const.}$, $a(0)=b(0)=0$, and with $b(x)$ bounded.

In Section \ref{secIV: nucleation}, we highlight on one simple pair of coefficients $a(x)$ and $b(x)$ the change of behaviour of the solution when we add nucleation as a boundary condition, as showed for different models, \emph{e.g.} \cite{calvo_doumic_perthame_long-time_2018,calvo_hingant_yvinec_long-time_2024}. We retrieve a similar result as \cite[Theorem 1.2]{calvo_doumic_perthame_long-time_2018}.

We note that the case where $\phi$ is decreasing is not treated in this work. This includes, in particular, the original coefficients of the Lifshitz-Slyozov model, namely $a(x)=x^{1/3}$ and $b(x)=1$. For these coefficients, as in the Lifshitz-Slyozov and Lifshitz-Slyozov-Wagner settings, we initially expected a behaviour similar to that described in \cite{niethammer_pego_non-self-similar_LSW_1999,niethammer_pego_lsw-model:LS_2001,niethammer_velazquez_convergence_LSW_2006,carrillo_goudon_numerical_2004}. However, numerical simulations suggest something different: the solution does not seem to converge asymptotically to a profile as it is escaping, it appears instead to converge towards a Dirac measure in the rescaled variables, implying that there exists no asymptotic profile.

\section{A rather classical behaviour: concentration into a Dirac mass} \label{secI: concentration}

In this section, we consider three pairs of coefficients $a(x)$ and $b(x)$ for which $\phi$ is increasing. We prove that, in each case, the distribution concentrates asymptotically into a Dirac mass. In the first two cases, Sections \ref{sec: a=1 b=xbeta} and \ref{sec: a=x1/2 b=x}, the proof relies on the closure of the ODE on $c(t)$, which we can either solve (as in Section \ref{sec: a=1 b=xbeta}) or either study its asymptotic behaviour (as in Section \ref{sec: a=x1/2 b=x}); then we use LaSalle's invariance principle to prove the asymptotic behaviour of $f$. In the last case, Section \ref{sec: a decreasing and bounded}, we prove the asymptotic behaviour using a Lyapunov function on the whole system, as in \cite{collet_goudon_vasseur_remarks_2002,calvo_hingant_yvinec_long-time_2024}. 
In the last part, Section \ref{sec: conj a=xalpha b=xbeta}, we conjecture the behaviour for power-laws kinetic coefficients.

We recall some properties of spaces of probability measures; for details see the book by D\"ull \emph{et al.} \cite{dull_spaces_2021}. Let $\Pc$ be the set of probability measures on $\R_{+}=(0,\infty)$. The Wasserstein metric on $\Pc$, for two
probability measures $\mu$ and $\nu$ on $\R_{+}$, may be defined by 
\[  W_{1}(\mu,\nu) = \sup \left\{ \int_{0}^{\infty}\varphi(x)(\mu-\nu)(dx)\, :\, \varphi\in \mathrm{Lip}_{1}(\R_{+})\right\}, \]
where $\mathrm{Lip}_{1}(\R_{+})$ denotes the space of Lipshitz-continuous function on $\R_{+}$ with Lipschitz constant less or equal to $1$. Note that the supremum can be restricted to considering functions with compact support; see \cite[Theorem
1.85]{dull_spaces_2021}. Finally, we define the vector subspace of probability measures with finite first moment,
\[ \Pc_{1} = \left\{ \mu \in \Pc \ , \quad \int_{0}^{\infty} x\mu(dx) <\infty \right\}\,.\]
The space $(\Pc_{1},W_{1})$ is a complete and separable metric space \cite[Theorem 1.78]{dull_spaces_2021}. Convergence in the
Wasserstein metric entails classical narrow convergence \cite[Theorem 1.92]{dull_spaces_2021}.

\subsection{\texorpdfstring{Case with $a(x)=1$ and $b(x)=x^\beta$}{}} \label{sec: a=1 b=xbeta}
Let $\lambda \geq 0$ and $\beta\in (0,1]$, the system \eqref{eq: system} rewrites as follows:
\begin{subnumcases}{\label{eq: system concentration simple}} 
    \partial_t f(t,x) + \partial_x((c(t)-x^\beta)f(t,x)) = 0, & $t>0$,\, $x>0$, \label{eq: eq f concentration simple}\\
    c(t)f(t,0) = 0, & $t>0$, \label{eq: bc f concentration simple}\\
    c'(t) = \lambda - c(t)\int_0^\infty f(t,x)dx, & $t>0$.
\end{subnumcases}

\begin{thm}
    Let $\lambda\geq 0$, $c^{\rm in}>0$ and $f^{\rm in} \in \Lrm^1(\Rp,(1+x)dx)$ a non-negative function such that 
    $\|f^{\rm in}\|_{\Lrm^1(\Rp)}=1$. We denote $x_\infty = \lambda^{1/\beta}$. 
    If
    \[ \int_0^\infty x^{\beta+1} f^{\rm in}(x)dx <+\infty, \] 
    then, the solution $(f,c)$ to \eqref{eq: system concentration simple} starting at $(f^{\rm in},c^{\rm in})$ satisfies
    \begin{equation}
        \lim_{t\to+\infty} c(t) = \lambda
    \end{equation}
    and
    \begin{equation}
        \lim_{t\to+\infty} W_1(f(t,\cdot),\delta_{x_\infty}) = 0.
    \end{equation}
    Moreover, there exists a positive constant $C$ such that for all $t\geq 0$,
        \[ |c(t) - \lambda| \leq |c^{\rm in}-\lambda|e^{-t} \quad\text{and}\quad  W_1(f(t,\cdot),\delta_{x_\infty}) \leq 
        \begin{cases} 
            \dfrac{C}{(1+t)^{\beta}},& \text{if}\quad 0<\beta<1,\\
            C (1+t)e^{-t},& \text{if}\quad \beta=1.
        \end{cases} \]
    \label{thm: concentration simple}
\end{thm}

\begin{rmk}
    In the case $0<\beta<1$, exponential convergence cannot be expected under our assumptions on the initial data. As illustrated by an example following the proof of the theorem, the convergence rate is, in general, at best polynomial. A natural question is whether the rate we obtain can be improved. In fact, the convergence rate depends strongly on the decay of the initial distribution, and hence on the moments that are assumed to be finite. In particular, one may expect that imposing a suitable exponential moment condition on the initial data would allow us to recover an exponential rate of convergence.
    \label{rmk: rate of convergence}
\end{rmk}

Before proving Theorem \ref{thm: concentration simple}, we observe that integrating \eqref{eq: eq f concentration simple} in $x\in\Rp$ and using \eqref{eq: bc f concentration simple} gives
\begin{align*}
    \frac{d}{dt}\int_0^\infty f(t,x)dx = c(t)f(t,0) = 0,
\end{align*}
and thus, from the condition on $f^{\rm in}$ we have, for all $t\geq 0$,
\begin{equation}
    \int_0^\infty f(t,x)dx = 1.
    \label{eq: concentration simple conservation integrale}
\end{equation}
Therefore, we obtain an equation for $c$ that does not depend on $f$, 
\[ c'(t) = \lambda - c(t) \]
which can be easily integrated to get, for all $t\geq 0$,
\begin{equation}
    c(t) = (c^{\rm in}-\lambda)e^{-t} + \lambda = c^{\rm in}e^{-t} + \lambda (1-e^{-t}).
    \label{eq: concentration simple sol c}
\end{equation}
It then remains to determine the long-time behaviour of $f$, which satisfy \eqref{eq: eq f concentration simple} and \eqref{eq: bc f concentration simple}, with $c$ the positive function given by \eqref{eq: concentration simple sol c}.

The proof proceeds in several steps, and is based on LaSalle's invariance principle. First, we introduce a functional $H$ in \eqref{eq: concentration simple lyapunov} and prove in Lemma \ref{lem: concentration simple lyapunov dissipation} that $H$ is a Lyapunov functional. This provides us uniform-in-time bound, stated in Lemma \ref{lem: concentration simple UIT bound}. Then, we establish compactness of the orbit, Lemma \ref{lem: concentration simple sous-suite compacite}. Finally, we identify 
the $\omega-$limit set thanks to the Lyapunov dissipation.

With $x_\infty$ defined above, let $\Phi: \Rp\to \R$ be the function defined by
\begin{equation}
\Phi(x) = \int_{x_\infty}^x(y^\beta - \lambda)dy. \label{function Phi}
\end{equation}
It is clear that $\Phi'(x) = x^\beta - \lambda$ and $\Phi(x) \geq 0$ for all non-negative values of $x$, with 
$\Phi(x)=0$ if and only if $x=x_\infty.$
Now, let us define an entropy functional along a solution $(f,c)$ by
\begin{equation}
    H(t) = \int_0^\infty \Phi(x)f(t,x)dx - \frac{(c^{\rm in}-\lambda)^2(1-e^{-2t})}{4}.
    \label{eq: concentration simple lyapunov}
\end{equation}
We shall prove that
\begin{equation}
    H'(t) \leq -\frac{1}{2}D(t)
    \label{eq: concentration simple lyapunov dissipation strong}
\end{equation}
where
\[ D(t) := \int_0^\infty (x^\beta-\lambda)^2 f(t,x)dx. \]

\begin{lem}
    Under the hypotheses of Theorem \ref{thm: concentration simple}, $t\mapsto H(t)$ is well-defined and for all $s<t$,
    \begin{equation*}
        H(t) + \frac{1}{2}\int_s^t D(\tau)d\tau \leq H(s).
    \end{equation*}
    \label{lem: concentration simple lyapunov dissipation}
\end{lem}

\begin{proof}
    Let $t\geq 0$, computing formally the derivative of $H$, we obtain
    \begin{align*}
        \frac{d}{dt}H(t) 
        &= \int_0^\infty \Phi'(x)(c(t)-x^\beta)f(t,x)dx - \frac{(c^{\rm in}-\lambda)^2}{2}e^{-2t} \\
        &= \int_0^\infty (x^\beta-\lambda)(c(t)-x^\beta)f(t,x)dx - \frac{(c^{\rm in}-\lambda)^2}{2}e^{-2t}.
    \end{align*}
    Since $ \displaystyle (x^\beta-\lambda)(c(t)-x^\beta) = -(x^\beta-\lambda)^2 + (c(t)-\lambda)(x^\beta-\lambda)$, we have
    \begin{align*}
        \frac{d}{dt}H(t) 
        &= -\int_0^\infty (x^\beta-\lambda)^2f(t,x)dx + (c(t)-\lambda)\int_0^\infty (x^\beta-\lambda)f(t,x)dx
        - \frac{(c^{\rm in}-\lambda)^2}{2}e^{-2t}.
    \end{align*}
    Then, from \eqref{eq: concentration simple conservation integrale} and Cauchy-Schwarz inequality, we have
    \[ \left| \int_0^\infty (x^\beta-\lambda)f(t,x)dx \right| \leq \left(\int_0^\infty (x^\beta-\lambda)^2f(t,x)dx\right)^{1/2}, \]
    thus
    \begin{align*}
        \frac{d}{dt}H(t) 
        &\leq -\int_0^\infty (x^\beta-\lambda)^2f(t,x)dx + |c(t)-\lambda|\left(\int_0^\infty (x^\beta-\lambda)^2f(t,x)dx\right)^{1/2}
        - \frac{(c^{\rm in}-\lambda)^2}{2}e^{-2t}.
    \end{align*}
    Recalling \eqref{eq: concentration simple sol c}, we have
        \begin{align*}
        \frac{d}{dt}H(t) 
        &\leq -\int_0^\infty (x^\beta-\lambda)^2f(t,x)dx 
        + |c^{\rm in}-\lambda|e^{-t}\left(\int_0^\infty (x^\beta-\lambda)^2f(t,x)dx\right)^{1/2}
        - \frac{(c^{\rm in}-\lambda)^2}{2}e^{-2t}, \\
    \end{align*}
    then from Young's inequality, we obtain
    \begin{align*}
        \frac{d}{dt}H(t) 
        &\leq -D(t) + \frac{1}{2}D(t) + \frac{|c^{\rm in}-\lambda|^2e^{-2t}}{2} - \frac{(c^{\rm in}-\lambda)^2}{2}e^{-2t} 
        = -\frac{1}{2}D(t) \leq 0.
    \end{align*}
\end{proof}

Note that equation \eqref{eq: concentration simple lyapunov dissipation strong} holds true with $\Phi$ replace by $\Phi_R(x)=\Phi(x)\chi_R(x)$, where $\chi_R$ a smooth cut-off function such that $\chi_R(x)=1$ if $0\leq x\leq R$ and $\chi_R(x)=0$ if $x\geq 2R$ (whenever $R>x_\infty$), following the now rigorous computations of the proof of Lemma \ref{lem: concentration simple lyapunov dissipation}. Then, the desired result follows from Fatou’s lemma applied to  \eqref{eq: concentration simple lyapunov} with $\Phi_R$ instead of $\Phi$.

\begin{lem}
    Under the hypothesis of Theorem \ref{thm: concentration simple},
    \begin{equation}
        \sup_{t\geq 0} \int_0^\infty x^{\beta+1}f(t,x)dx < +\infty.
    \end{equation}
    \label{lem: concentration simple UIT bound}
\end{lem}

\begin{proof}
    The bound holds because $f(t,\cdot) \in \Lrm^1(\Rp)$ and $H(t)\leq H(0)$. 
\end{proof}

\begin{lem}
    Assume the hypothesis of Theorem \ref{thm: concentration simple}.
    Consider an increasing sequence $\{t_n\}_{n\geq 1}$ with $t_n\to+\infty$. 
    For $T>0$, set $f^n(t,\cdot) = f(t+t_n,\cdot)$ for $t\in [0,T]$ and $n\geq 1$. 
    We have that $\{f^n\}_{n\geq 1}$ is relatively sequentially compact in $\mathcal{C}([0,T],\mathcal{P}_1)$.
    \label{lem: concentration simple sous-suite compacite}
\end{lem}

\begin{proof}
    We apply Arzelà-Ascoli theorem:
    \begin{itemize}
        \item Let $K>0$,
        \[ \mathcal{K} = \left\{ \mu \in \mathcal{P}_1 \, : \, \int_0^\infty x^{\beta+1} \mu(dx) \leq K \right\} \]
        is sequentially compact in $(\mathcal{P}_1,W_1)$. It is a consequence of Prokhorov's theorem and the uniform 
        integrability of the first moment and \cite[Theorem 1.92]{dull_spaces_2021}. 
        Finally, from Lemma \ref{lem: concentration simple UIT bound} we can choose $K$ large enough such that 
        $f(t,\cdot)\in\mathcal{K}$ for all $t\geq 0$.
        \item We prove equicontinuity. For $\varphi \in \mathcal{C}(\Rp)$ with $Lip(\varphi)\leq 1$, we multiply \eqref{eq: eq f concentration simple} by $\varphi$ and integrate by parts to get
        \[ \left| \int_0^\infty \varphi(x)(f(t,x)-f(s,x))dx \right| 
        \leq \int_s^t \int_0^\infty |c(\sigma) - x^\beta|f(\sigma,x)dx d\sigma. \]
        However, from the uniform-in-time bound in Lemma \ref{lem: concentration simple UIT bound} and knowing $c$ in 
        \eqref{eq: concentration simple sol c}, there exists a constant $C>0$, such that
        \begin{align*}
            \left| \int_0^\infty \varphi(x)(f(t,x)-f(s,x))dx \right| 
            &\leq \int_s^t (c(\sigma)+1)\int_0^\infty (1+x^{\beta+1})f(\sigma,x)dx 
            \leq C(t-s)
        \end{align*} 
        and the results follows.
    \end{itemize}
\end{proof}

\begin{proof}[Proof of Theorem \ref{thm: concentration simple}]
    It remains to identify the limit using the dissipation. From Lemma \ref{lem: concentration simple sous-suite compacite}, and 
    since the entropy functional $H$ is non-negative and non-increasing, along a subsequence there exists a function $\bar f$ which 
    belongs to $\mathcal{C}([0,T],\mathcal{P}_1)$ such that
    \[ \lim_{n\to +\infty} \sup_{t\in[0,T]} W_1(f^n(t,\cdot),\bar f(t,\cdot)) = 0. \]
    Thus, for all $t\in [0,T]$, 
    \[ D(t) = \int_0^\infty (x^\beta-\lambda)^2 \bar f(t,x)dx = 0. \]
    This implies that the support of $\bar f(t,\cdot)$ is $x_\infty=\lambda^{1/\beta}$, therefore a Dirac of mass $1$.
    The conclusion holds since the limit is uniquely defined for arbitrary sequence $\{t_n\}_{n\geq 1}$ and the limit for $c$ is 
    straightforward from \eqref{eq: concentration simple sol c}.

    It remains to prove the speed of convergence. We start with the case $\beta=1$. The equation for the characteristics $X(t):= X(t;0,x_0)$ for $x_0\geq 0$ is 
    \[ X'(t) = c(t) - X(t)^\beta = c^{\rm in}e^{-t} + \lambda\left(1-e^{-t}\right) - X(t). \]
    Let $Z(t) = X(t)-x_\infty$, we obtain $Z'(t)+Z(t) = \left(c^{\rm in}-\lambda\right)e^{-t}$ for $t\geq 0$, and therefore
    \[ |X(t)-x_\infty| \leq |X(0)-x_\infty|e^{-t} + |c^{\rm in}-\lambda|te^{-t} \leq C(1+x_0)(1+t)e^{-t}, \]
    where $C$ denotes a positive constant independent of $x_0$.
    From the pushforward identity
    \[ \int_0^\infty \psi(x)f(t,dx) = \int_0^\infty \psi(X(t;0,x))f^{\rm in}(dx) \text{ for all measurable }\psi, \]
    choosing $\psi(x)=|x-x_\infty|$, we obtain
    \begin{align*} 
        W_1(f(t,\cdot),\delta_{x_\infty}) 
        &= \int_0^\infty |x-x_\infty|f(t,dx) = \int_0^\infty |X(t;0,x)-x_\infty|f^{\rm in}(dx) \\
        &\leq C (1+t)e^{-t}\int_0^\infty (1+x)f^{\rm in}(dx)
    \end{align*}
    Then, from Lemma \ref{lem: concentration simple UIT bound}, there exists a positive constant, still denoted $C$, such that
    \[ W_1(f(t,\cdot),\delta_{x_\infty}) \leq C (1+t)e^{-t}. \]
    We now establish the convergence rate in the case $0<\beta<1$. Recall that, for any $x_0\geq 0$, the characteristic $X(t):=X(t;0,x_0)$ satisfies
    \[ X'(t) = c(t) - X(t)^\beta = c^{\rm in}e^{-t} + \lambda\left(1-e^{-t}\right) - X(t)^\beta. \]
    We set $R=2^{1/\beta}\max\left\{(c^{\rm in})^{1/\beta},x_\infty\right\}\geq x_\infty$. Since $c(t) \leq \max\left\{c^{\rm in},\lambda\right\}$ we have $c(t)-x^\beta \leq -\frac{1}{2} x^\beta$, for all $x\geq R$, $t\geq 0$. For $x_0>R$, we define the first time at which the characteristic reaches the interval $[0,R]$ by $\tau(x_0) := \inf \left\{t\geq 0 ~:~ X(t;0,x_0)\leq R \right\}$. By the above estimates, $X'(t)\leq -\frac{1}{2}X(t)^\beta$ for all $t<\tau(x_0)$. Multiplying by $(1-\beta)X(t)^{-\beta}$ and integrating over $(0,\tau(x_0))$, we obtain
    \[ \tau(x_0) \leq \frac{2}{1-\beta}\left(x_0^{1-\beta}-R^{1-\beta}\right) \leq C_{\beta,R} (1+x_0)^{1-\beta}\]
    where $C_{\beta,R}>0$ depends only on $\beta$ and $R$.  
    We now turn to the behaviour of the characteristics once they have entered a bounded interval. On one hand, the characteristic equation can be viewed as a non-autonomous perturbation (and vanishing for large times) perturbation of the autonomous limit equation 
    \begin{equation}
        Y'(t) = \lambda - Y(t)^\beta,
        \label{eq: perturbation autonomous limit}
    \end{equation}
    whose equilibrium solution is $Y(t)\equiv x_\infty.$ Let $\varphi(t,x_0)$ be the solution of this limit equation with $Y(0)=x_0$. Then, the nonlinear variation of parameters formula \cite[Theorem 2.6.3]{lakshmikantham_DifferentialIntegralInequalities_1969} gives 
    \begin{equation}
        X(t) - x_\infty = \varphi(t,x_0) - x_\infty +(c^\text{in}-\lambda)\int_0^t D_2 \varphi(t-s,X(s))e^{-s}\,ds, 
        \label{eq: nonlinear variation parameter}
    \end{equation}
    where $D_2\varphi(\cdot,\cdot)$ denotes the derivative of $\varphi$ with respect to its second variable. Now, if $g(y)=\lambda-y^\beta$ then $-\alpha :=g'(x_\infty) = -\beta x_\infty^{\beta -1} = - \beta\lambda^{1-\frac{1}{\beta}} < 0$, and so linearizing the autonomous limit ODE \eqref{eq: perturbation autonomous limit} at the equilibrium $x_\infty$ gives
    \[ \left|\varphi(t,x_0) - x_\infty\right| \leq C(1+x_0) e^{-\alpha t}, \]
    for some positive constant $C$ independent of $x_0$. On the other hand, the derivative of the solution $\varphi(t-s, X(s))$ with respect to the second variable, which is the initial condition $X(s)$, satisfies the linear variational equation \cite[Theorem 3.3]{hale_OrdinaryDifferentialEquations_1980}
    \[ \frac{d}{dt}D_2\varphi(t-s, X(s)) = g'(\varphi(t-s, X(s)))D_2\varphi(t-s, X(s)) \]
    with initial condition $D_2\varphi(0, X(s))=1$. So, solving this linear initial value problem we obtain
    \[ D_2\varphi(t-s, X(s)) = \exp\left(- \beta\int_s^t\varphi(\tau-s, X(s))^{\beta-1}d\tau\right). \]
    Since the characteristic remains in $[0,R]$ once it has entered this interval, and since $R\geq x_\infty$, the solution of the autonomous limit equation starting from $X(s)$ also remains bounded above by $R$. Now, from \eqref{eq: perturbation autonomous limit} we get immediately $0 \leq \varphi(t,x_0) \leq \|\varphi\|_\infty:=\max\{\lambda^{1/\beta}, x_0\} = R$, for all $t, x_0\leq R,$ and since $\beta \in (0,1]$ we conclude that
    \[ \left|D_2\varphi(t-s, X(s)) \right| \leq e^{-\beta\|\varphi\|_\infty^{\beta-1}(t-s)}. \]
    We set $\gamma = \min\{\alpha, \beta\|\varphi\|_\infty^{\beta-1}\} \min\left\{\beta\lambda^{1-1/\beta},\beta R^{\beta-1}\right\} = \beta R^{\beta-1}$, where the last equality follows from $R\geq x_\infty$ and $\beta-1\leq0$. 
    Then, plugging the above estimates into \eqref{eq: nonlinear variation parameter} gives for all $t\geq 0$ and $x_0\leq R$,
    \begin{equation*}
        \left|X(t) - x_\infty\right| 
        \leq C(1+x_0)e^{-\gamma t}\left(1 + \int_0^t e^{-(1-\gamma)s}ds\right).
    \end{equation*}
    In particular, for every $0<\mu<\min\{\gamma,1\}$, there exists a positive constant C, independent of $x_0\in[0,R]$, such that
    \[ |X(t)-x_\infty| \leq C(1+x_0)e^{-\mu t}, \, t\geq0. \]
    On the other hand, by definition of $\tau(x_0)$, we have $X(t;0,x_0)\leq R$ for all $t\geq \tau(x_0)$. Combining this observation with the estimates obtained above, we deduce that
    \begin{equation}
        |X(t;0,x_0)-x_\infty| \leq 
        \begin{cases}
            C(1+x_0), & t<\tau(x_0), \\
            C(1+x_0)e^{-\mu(t-\tau(x_0))}, & t\geq \tau(x_0). 
        \end{cases} 
    \end{equation}
    Recall that the solution is given by the pushforward of the initial distribution along the characteristics, namely
    \[ \int_0^\infty \psi(x)f(t,dx) = \int_0^\infty \psi(X(t;0,x))f^{\rm in}(dx) \text{ for all measurable }\psi, \]
    choosing $\psi(x)=|x-x_\infty|$, in the case $\gamma\neq 1$, we obtain
    \begin{align*} 
        W_1(f(t,\cdot),\delta_{x_\infty}) 
        &= \int_0^\infty |x-x_\infty|f(t,dx) = \int_0^\infty |X(t;0,x_0)-x_\infty|f^{\rm in}(dx_0) \\
        &= \int_{\{x_0\leq t\}}  |X(t;0,x_0)-x_\infty|f^{\rm in}(dx_0) + \int_{\{x_0>t\}} |X(t;0,x_0)-x_\infty|f^{\rm in}(dx_0)
    \end{align*}
    We first consider the contribution from initial sizes $x_0\leq t$. By the estimate on the time needed for the characteristics to enter $[0,R]$, we have $\tau(x_0)\leq \frac{2}{1-\beta}(1+x_0)^{1-\beta} \leq \frac{2}{1-\beta}(1+t)^{1-\beta}$. Moreover, since $(1+t)^{1-\beta}/t \xrightarrow[t\to+\infty]{}0$, there exists $T>0$ such that $\frac{2}{1-\beta}(1+t)^{1-\beta}\leq \frac{t}{2}$ for all $t\geq T$. Consequently, $t-\tau(x_0)\geq t/2$ whenever $x_0\leq t$ and $t\geq T$. It follows that
    \[ \int_{\{x_0\leq t\}}  |X(t;0,x_0)-x_\infty|f^{\rm in}(dx_0) \leq Ce^{-\mu t/2}\int_0^\infty (1+x_0)f^{\rm in}(dx_0). \]
    We now turn to the contribution from the tail $x_0>t$. Using the uniform estimate $|X(t;0,x_0)-x_\infty|\leq C(1+x_0)$, we obtain
    \begin{multline*}
        \int_{\{x_0>t\}} |X(t;0,x_0)-x_\infty|f^{\rm in}(dx_0)
        \leq C \int_{\{x_0>t\}} (1+x_0)f^{\rm in}(dx_0) \\
        \leq \frac{C}{(1+t)^\beta}\int_0^\infty (1+x_0)^{1+\beta}f^{\rm in}(dx_0).
    \end{multline*}
    Combining the two estimates, and using the fact that the exponential term is bounded by a constant times $(1+t)^{-\beta}$, we conclude that there exists a positive constant $C$ such that
    \begin{equation}
        W_1(f(t,\cdot),\delta_{x_\infty}) \leq \frac{C}{(1+t)^{\beta}} \text{ for all } t\geq T.
        \label{eq: concentration simple speed convergence 1}
    \end{equation} 
    Finally, for $0\leq t\leq T$, the uniform-in-time bound $|X(t;0,x_0)-x_\infty|\leq C(1+x_0)$ and the  one provided by Lemma \ref{lem: concentration simple UIT bound} gives
    \begin{equation}
        W_1(f(t,\cdot),\delta_{x_\infty}) 
        \leq C\int_0^\infty (1+x_0)f^{\rm in}(dx_0) \leq C\frac{(1+T)^{\beta}}{(1+t)^{\beta}}\int_0^\infty (1+x_0)f^{\rm in}(dx_0) \leq \frac{C}{(1+t)^{\beta}}.
        \label{eq: concentration simple speed convergence 2}
    \end{equation}
    Hence, combining \eqref{eq: concentration simple speed convergence 1} and \eqref{eq: concentration simple speed convergence 2} we obtain the desired estimate.
\end{proof}

We now address the question raised in Remark \ref{rmk: rate of convergence}. We consider the particular case $c^{\rm in}=\lambda$, for which $c(t)=\lambda$ for all $t\geq 0$. The characteristic equation then reads $X'(t)=\lambda-X(t)^\beta\geq -X(t)^\beta$ which, upon integration over $(0,t)$, yields $X(t)^{1-\beta}\geq x_0^{1-\beta}-(1-\beta)t$. In particular, if $x_0^{1-\beta}\geq 2(1-\beta)t$, then $X(t)\geq 2^{-1/(1-\beta)}x_0$. Consequently, there exists a positive constant $C_\beta$, depending only on $\beta$, such that $|X(t)-x_\infty|\geq C_\beta x_0$ whenever $x_0\geq C_\beta(1+t)^{1/(1-\beta)}$. It follows that
\[ W_1(f(t,\cdot),\delta_{x_\infty}) \geq C_\beta \int_{C_\beta(1+t)^{1/(1-\beta)}}^{\infty} x_0f^{\rm in}(x_0)dx_0. \]
In order to make the lower bound explicit, we choose $f^{\rm in} = \frac{q-1}{(1+x)^q}$ with $q>2+\beta$. The initial distribution satisfies $\int_0^\infty (1+x)^{1+\beta}f^{\rm in}(x)dx <+\infty$. For $t$ sufficiently large, so that $C_\beta(1+t)^{1/(1-\beta)}\geq 1$, we therefore obtain
\begin{align*}
    W_1(f(t,\cdot),\delta_{x_\infty}) 
    &\geq C_\beta\int_{C_\beta(1+t)^{1/(1-\beta)}}^{\infty} \frac{x}{(1+x)^q}dx \\
    &\geq C_\beta\int_{C_\beta(1+t)^{1/(1-\beta)}}^{\infty} \frac{x}{(2x)^q}dx \\
    &\geq C_\beta^{3-q} \frac{2^{-q}}{q-2}(1+t)^{-\frac{q-2}{1-\beta}}.
\end{align*}
This shows that, for this choice of initial data, the convergence cannot occur at a rate faster than the polynomial rate $(1+t)^{-\frac{q-2}{1-\beta}}$. In particular, exponential convergence cannot hold in general under the sole assumption of a finite $(1+\beta)-$moment, or in fact any polynomial moment.

\subsection{\texorpdfstring{Case with $a(x)=x^{1/2}$ and $b(x)=x$}{}} \label{sec: a=x1/2 b=x}

Let $\lambda \geq 0$, the system \eqref{eq: system} rewrites as follows:
\begin{subnumcases}{\label{eq: concetration alpha=1/2 equations}} 
    \partial_t f(t,x) + \partial_x(x^{1/2} (c(t)-x^{1/2})f(t,x)) = 0, & $t>0$, \, $x>0$, \label{eq: concetration alpha=1/2 equations edp}\\
    \displaystyle\lim_{x\to 0} \, x^{1/2}(c(t)-x^{1/2})f(t,x) = 0, & $t>0$, \label{eq: concetration alpha=1/2 equations bc}\\
    \displaystyle c'(t) = \lambda - c(t)\int_0^\infty x^{1/2} f(t,x)dx, & $t>0$. \label{eq: concetration alpha=1/2 equations edo}
\end{subnumcases}

We mention that a boundary condition is needed despite $v(t,0)=a(0)c(t)-b(0)=0$ for all $t\geq 0$ because the flux is singular in $0$. We refer to \cite[Section 4]{calvo_hingant_yvinec_initial-boundary_2021} for more details on this type of singular flux at $\{x=0\}$.

\begin{thm}
    Let $\lambda > 0$, $c^{\rm in}>0$ and $f^{\rm in} \in \Lrm^1(\Rp,(1+x)dx)$ a non-negative function such that 
    $\|f^{\rm in}\|_{\Lrm^1(\Rp)}=1$, $\int_0^\infty x^{1/2}f^{\rm in}(x)dx =: \rho_{1/2}$.
    If
    \[ \int_0^\infty x^{3/2} f^{\rm in}(x)dx <+\infty, \] 
    then, the solution $(f,c)$ to \eqref{eq: concetration alpha=1/2 equations} starting at $(f^{\rm in},c^{\rm in})$ satisfies
    \begin{equation}
        \lim_{t\to+\infty} c(t) = \sqrt{\lambda}
    \end{equation}
    and
    \begin{equation}
        \lim_{t\to+\infty} W_1(f(t,\cdot),\delta_{\lambda}) = 0.
    \end{equation}
    Moreover, there exists positive constants $C,K$ and $\gamma = \gamma(\lambda) \in (0,1/2)$ such that for all $t\geq 0$,
    \[ |c(t) - \sqrt{\lambda}| \leq Ke^{-\gamma t} \quad\text{and}\quad  W_1(f(t,\cdot),\delta_{\lambda}) \leq Ce^{-\gamma t}. \]
    \label{thm: concentration alpha=1/2}
\end{thm}

As before, the proof relies on the closing the equation of $c$. Indeed, integrating in $x\in\Rp$ the equation for $f$ and using the boundary condition, we observe that
\[ \frac{d}{dt}\int_0^\infty f(t,x)dx = 0 \]
and thus $\int_0^\infty f(t,x)dx = \|f^{\rm in}\|_{\Lrm^1(\Rp)}=1$. Doing the same after first multiplying the first equation in
\eqref{eq: concetration alpha=1/2 equations} by $x^{1/2}$ then gives
\begin{align*}
    \frac{d}{dt}\int_0^\infty x^{1/2}f(t,x)dx &= \frac{1}{2}c(t)\int_0^\infty f(t,x)dx - \frac{1}{2}\int_0^\infty x^{1/2}f(t,x)dx \\
    &=  \frac{1}{2}c(t) - \frac{1}{2}\int_0^\infty x^{1/2}f(t,x)dx,
\end{align*}
thus, for all $t\geq 0$,
\[ 
\int_0^\infty x^{1/2}f(t,x)dx = \rho_{1/2}e^{-t/2} + \frac{1}{2}e^{-t/2}\int_0^t c(s)e^{s/2}ds. 
\]
Therefore, we retrieve again an equation on $c$ independent on $f$, that is
\begin{equation}
    c'(t) = \lambda - \rho_{1/2}e^{-t/2}c(t) - \frac{1}{2}\left(\int_0^t c(s)e^{s/2}ds\right)e^{-t/2}c(t).
\end{equation}

The proof proceeds in several steps, and is based twice on LaSalle's invariance principle. First, we determine the limit of $c$ after proving a uniform-in-time bound on $c$, and then give an exponential rate of convergence in Lemma \ref{lem: concentration alpha=1/2 c to sqrt lambda}. Next, we introduce a functional $H$ in \eqref{eq: concentration alpha=1/2 def lyapunov} and prove in Lemma \ref{lem: concentration alpha=1/2 lyapunov} that $H$ is a Lyapunov functional. This provides us with the uniform-in-time bound stated in Lemma \ref{lem: concentration alpha=1/2 uniform bounds}. Then, we establish compactness of the orbit, Lemma \ref{lem: concentration alpha=1/2 sous-suite compacite}. Finally, we identify the $\omega-$limit set thanks to the Lyapunov dissipation.

\begin{lem}
    Under the hypotheses of Theorem \ref{thm: concentration alpha=1/2}, we have 
    \begin{equation*}
        \left\{
        \begin{aligned}
            c(t) &\xrightarrow[t\to+\infty]{} \sqrt{\lambda} \\
            e^{-t/2}\int_0^t c(s)e^{s/2}ds &\xrightarrow[t\to+\infty]{} 2\sqrt{\lambda}.
        \end{aligned}
        \right.
    \end{equation*}
    Moreover, there exists $\gamma \in (0,1/2)$ and $K>0$ such that
    \[ |c(t)-\sqrt{\lambda}| \leq Ke^{-\gamma t}. \]
    \label{lem: concentration alpha=1/2 c to sqrt lambda}
\end{lem}

\begin{proof}
    With $I(t) = \int_0^t c(s)e^{s/2}ds$ we obtain
    \begin{equation*}
        \left\{
        \begin{aligned}
            c'(t) &= \lambda -\rho_{1/2}e^{-t/2}c(t) - \frac{1}{2}I(t)e^{-t/2}c(t), \\
            I'(t) &= e^{t/2}c(t).
        \end{aligned}
        \right.
    \end{equation*}
    Then, letting $J(t) = e^{-t/2}I(t)$, x
    \begin{equation*}
        \left\{
        \begin{aligned}
            c'(t) &= \lambda - \frac{1}{2}J(t)c(t) - \rho_{1/2}e^{-t/2}c(t), \\
            J'(t) &= c(t) - \frac{1}{2}J(t).
        \end{aligned}
        \right.
    \end{equation*}

    First, we prove that $c$ is uniformly bounded in time. Let us start by observing that if for some $t> \tau> 0$
    we have $c(s)\geq m>0$ when $s\in[t-\tau, t]$, then
        \[ J(t) = e^{-t/2}\int_0^t c(s)e^{s/2}ds \geq e^{-t/2}m\int_{t-\tau}^t e^{s/2}ds = 2m(1-e^{-\tau/2}), \]
        and thus
    \begin{equation} 
    c'(t) \leq \lambda - m\left(1-e^{-\tau/2}\right)c(t) \leq \lambda - m^2\left(1-e^{-\tau/2}\right). \label{boundc'}
    \end{equation}
    We shall prove the uniform boundedness of $c$ by contradiction, showing that if $c$ is unbounded we can choose $m$ and $\tau$ such that the right-hand side of \eqref{boundc'} is negative when $c$ approaches $2m$. First note that in order to have the right-hand side of \eqref{boundc'} negative we must have $\tau > - 2\ln\Bigl(1-\tfrac{\lambda}{m^2}\Bigr)$. 

    Suppose $c$ is unbounded and let $t_0$ be such that $c(t_0)=2m$. From the equation for $c$ we know that $c'(t) \leq \lambda$ and so the graph of $c(t)$ for $t=t_0-\tau<t_0$ is always above the graph of the straight line with slop $\lambda$ and passing through the point $(t_0, 2m)$, i.e., $c(t) \geq 2m + (t-t_0)\lambda = 2m -\tau\lambda.$ Then, if we take $\tau < \frac{m}{\lambda}$, we have $c(t) > m$ for $t\in (t_0-\tau, t_0).$ Observe now that for all $\lambda>0$ there exists a unique $m_\lambda>\sqrt{\lambda}$ such that, for all $m>m_\lambda$, we have $ - 2\ln\bigl(1-\tfrac{\lambda}{m^2}\bigr) < \frac{m}{\lambda}$. From the assumption of unboundedness of $c$ we can, without loss of generality, take above $m>m_\lambda$ and hence,
    for $\tau \in \Bigl(- 2\ln\bigl(1-\tfrac{\lambda}{m^2}\bigr) , \frac{m}{\lambda}\Bigr)$, get simultaneously $c(t_0)=2m,$ $c(s)>m$ and $c'(s) < 0$ for all $s\in (t_0-\tau, t_0)$. But this implies that $c(t)$ cannot be bigger that $2m$ for $t>t_0$ sufficiently close to $t_0$. Hence, it cannot be bigger than $2m$, a contradiction with the unboundedness assumption.

    We now proceed to prove the convergence of $c$ towards $\sqrt{\lambda}$. Let $\eta = \|c\|_{\Lrm^\infty(\Rp)}/\sqrt{\lambda}$, we define the following functional
    \[ V(t) = \left(c(t)-\sqrt{\lambda}-\sqrt{\lambda}\ln\left(\frac{c(t)}{\sqrt{\lambda}}\right)\right)
    + \frac{1}{4}(J(t)-2\sqrt{\lambda})^2 - \frac{\eta}{2}\rho_{1/2}^2(1-e^{-t}), \]
    which is bounded from below. We have
    \begin{align*}
        \frac{d}{dt}V(t) 
        &= (c(t)-\sqrt{\lambda})\left(\frac{\lambda}{c(t)}-\frac{1}{2}J(t)\right)
        + \frac{1}{2}\left(J(t)-2\sqrt{\lambda}\right)\left(c(t)-\sqrt{\lambda}\right) 
        -\frac{1}{4}\left(J(t)-2\sqrt{\lambda}\right)^2 \\
        &~~~ -\left(c(t)-\sqrt{\lambda}\right)\rho_{1/2}e^{-t/2} - \frac{\eta}{2}\rho_{1/2}^2e^{-t}
    \end{align*}
    then, using Young's inequality, we obtain
    \begin{align*}
        \frac{d}{dt}V(t) 
        &= - \frac{\sqrt{\lambda}}{c(t)}\left(c(t)-\sqrt{\lambda}\right)^2 - \frac{1}{4}\left(J(t)-2\sqrt{\lambda}\right)^2 
        + \frac{1}{2\eta}(c(t)-\sqrt{\lambda})^2 + \frac{\eta}{2}\rho_{1/2}^2e^{-t} - \frac{\eta}{2}\rho_{1/2}^2e^{-t} \\
        &= -\left(\frac{\sqrt{\lambda}}{c(t)} - \frac{1}{2\eta}\right)\left(c(t)-\sqrt{\lambda}\right)^2 
        - \frac{1}{4}\left(J(t)-2\sqrt{\lambda}\right)^2.
    \end{align*}
    Since $\eta = \|c\|_{\Lrm^\infty(\Rp)}/\sqrt{\lambda}$, then $\frac{\sqrt{\lambda}}{c(t)} - \frac{1}{2\eta} > 0$, which implies 
    that 
    \[ \frac{d}{dt}V(t) = -\left(\frac{\sqrt{\lambda}}{c(t)} - \frac{1}{2\eta}\right)\left(c(t)-\sqrt{\lambda}\right)^2 
        - \frac{1}{4}\left(J(t)-2\sqrt{\lambda}\right)^2 \leq 0. \]
    Using LaSalle's invariance principle, we obtain that
    \begin{equation*}
        c(t) \xrightarrow[t\to +\infty]{} \sqrt{\lambda} \text{ and } 
        J(t) = e^{-t/2}\int_0^t c(s)e^{s/2}ds \xrightarrow[t\to +\infty]{} 2\sqrt{\lambda}.
    \end{equation*}

    It remains to prove the convergence rate. Let $d(t) = c(t)-\sqrt{\lambda}$ and $k(t) = J(t)-2\sqrt{\lambda}$, we obtain
    \begin{equation*}
        \left\{
        \begin{aligned}
            d'(t) &= -\sqrt{\lambda}d(t) - \frac{\sqrt{\lambda}}{2}k(t) - \frac{1}{2}d(t)k(t) - \rho_{1/2}c(t)e^{-t/2}, \\
            k'(t) &= d(t) - \frac{1}{2}k(t),
        \end{aligned}
        \right.
    \end{equation*}
    which we rewrite
    \[ Z(t) = AZ(t) + R(t,z) \]
    with
    \[ A = 
    \begin{pNiceMatrix}
        -\sqrt{\lambda} & -\sqrt{\lambda}/2 \\
        1 & -1/2 \\
    \end{pNiceMatrix}
    \text{ and }
    |R(t,z)| = \mathcal{O}\left(|Z(t)|^2\right) + \mathcal{O}\left(e^{-t/2}\right) \]
    since $c$ is uniformly bounded in time. Let $\mu = -\max\left\{\Re(Sp(A))\right\} >0$, the linear decay is $e^{-\mu t}$
    which implies that the non-linear part is $\mathcal{O}\left(e^{-2\mu t}\right)$, and finally using Hartman-Grobman's theorem, 
    we obtain
    \[ |Z(t)| \leq K e^{-\gamma t} \]
    with $K>0$ and $\gamma = \min\{1/2,\mu\}$, because of the non-autonomous part. We note that $\mu$ is entirely determined by $\lambda$, with $\mu\geq\frac{1}{2}$ if and only if $\lambda\geq\frac{1}{4}$, and is given by
    \[ \mu = \begin{cases}
        \frac{\sqrt{\lambda}+\frac{1}{2}}{2} - \frac{\sqrt{\lambda-3\sqrt{\lambda}+\frac{1}{4}}}{2} & \text{if } \lambda-3\sqrt{\lambda}+\frac{1}{4}\geq 0, \\
        \frac{\sqrt{\lambda}+\frac{1}{2}}{2} & \text{if } \lambda-3\sqrt{\lambda}+\frac{1}{4}<0.
    \end{cases}\]
\end{proof}

From the uniform-in-time bound on $c$ in Lemma \ref{lem: concentration alpha=1/2 c to sqrt lambda}, we obtain a uniform-in-time bound on the $a^{th}-$moment of $f$, namely
\begin{lem}
    Under the hypotheses of Theorem \ref{thm: concentration alpha=1/2}, there exists a constant $\kappa_{1/2}$ such that
    \begin{equation}
        \sup_{t\geq 0} \int_0^\infty x^{1/2}f(t,x)dx \leq \kappa_{1/2}.
        \label{eq: concentration alpha=1/2 borne unif Malpha}
    \end{equation}
    \label{lem: concentration alpha=1/2 UIT bound ath moment}
\end{lem}

The proof of Lemma \ref{lem: concentration alpha=1/2 UIT bound ath moment} is a straightforward computation of the $a^{th}-$moment of $f$. Lemmas \ref{lem: concentration alpha=1/2 c to sqrt lambda} and \ref{lem: concentration alpha=1/2 UIT bound ath moment} allow us to define, in equation \eqref{eq: concentration alpha=1/2 def lyapunov}, an entropy functional for the system \eqref{eq: concetration alpha=1/2 equations}, and we prove in Lemma \ref{lem: concentration alpha=1/2 lyapunov} that this functional is a Lyapunov functional.

In analogy to what was done in the proof of Theorem~\ref{thm: concentration simple}, we take now the function
\[ \Phi(x) = \int_\lambda^x \left(\sqrt{y}-\sqrt{\lambda}\right) dy\]
corresponding to \eqref{function Phi}, and, corresponding to \eqref{eq: concentration simple lyapunov}, we define, along a solution $(f,c)$ of \eqref{eq: concetration alpha=1/2 equations},
the functional $H$ by
\begin{equation}
    H(t) = \int_0^\infty \Phi(x)f(t,x)dx - \frac{K^2 \kappa_{1/2}}{2}\int_0^t e^{-2\gamma s}ds,
    \label{eq: concentration alpha=1/2 def lyapunov}
\end{equation}
where the constants $K$ and $\gamma$ come from Lemma~\ref{lem: concentration alpha=1/2 c to sqrt lambda} 
and $\kappa_{1/2}$ comes from \eqref{eq: concentration alpha=1/2 borne unif Malpha}. As in Section \ref{sec: a=1 b=xbeta} we shall prove that 
\[ H'(t) \leq -\frac{1}{2}D(t) = -\frac{1}{2}\int_0^\infty \left(x^{1/2}-\lambda^{1/2}\right)^2x^{1/2}f(t,x)dx \leq 0. \]

\begin{lem}
    Under the hypotheses of Theorem \ref{thm: concentration alpha=1/2}, $t\mapsto H(t)$ is well-defined, bounded from below, and for all $s<t$,
    \[ H(t) + \frac{1}{2}\int_s^t D(\tau)d\tau \leq H(s). \]
    \label{lem: concentration alpha=1/2 lyapunov}
\end{lem}

\begin{proof}
    Let $t\geq 0$, computing formally the derivative of $H$, we have
    \begin{align*}
        \frac{d}{dt}H(t) &= \int_0^\infty \Phi'(x)(x^{1/2}c(t)-x)f(t,x)dx - \frac{K^2 \kappa_{1/2}}{2}e^{-2\gamma t} \\
        &= \int_0^\infty (x^{1/2}-\lambda^{1/2})x^{1/2}(c(t)-x^{1/2})f(t,x)dx - \frac{K^2 \kappa_{1/2}}{2}e^{-2\gamma t}.
    \end{align*}
    Since $\displaystyle (x^{1/2}-\lambda^{1/2})(c(t)-x^{1/2}) = -(x^{1/2}-\lambda^{1/2})^2 + (c(t)-\lambda^{1/2})(x^{1/2}-\lambda^{1/2})$, we have
    \begin{multline*}
        \frac{d}{dt}H(t) = -\int_0^\infty (x^{1/2}-\lambda^{1/2})^2 x^{1/2}f(t,x)dx 
        + (c(t)-\lambda^{1/2})\int_0^\infty (x^{1/2}-\lambda^{1/2})x^{1/2}f(t,x)dx \\
        - \frac{K^2 \kappa_{1/2}}{2}e^{-2\gamma t},
    \end{multline*}
    and then using Cauchy-Schwarz inequality, we obtain
    \[ \left| \int_0^\infty (x^{1/2}-\lambda^{1/2})x^{1/2}f(t,x)dx \right| 
    \leq \left(\int_0^\infty (x^{1/2}-\lambda^{1/2})^2 x^{1/2}f(t,x)dx\right)^{1/2} 
    \left(\int_0^\infty x^{1/2}f(t,x)dx\right)^{1/2}.\]
    Therefore, using the uniform bound \eqref{eq: concentration alpha=1/2 borne unif Malpha}, and Young's inequality yields
    \[ \frac{d}{dt}H(t) \leq -\frac{1}{2}\int_0^\infty (x^{1/2}-\lambda^{1/2})^2 x^{1/2}f(t,x)dx 
    + \frac{\kappa_{1/2}}{2}(c(t)-\lambda^{1/2})^2 - \frac{K^2 \kappa_{1/2}}{2}e^{-2\gamma t}. \]
    However, from Lemma \ref{lem: concentration alpha=1/2 c to sqrt lambda}, we have that
    \[ |c(t)-\lambda^{1/2}|^2 \leq Ke^{-\gamma t}, \]
    this leads to
    \[ \frac{d}{dt}H(t) \leq -\frac{1}{2}D(t) \leq 0. \]
\end{proof}

\begin{lem}
    Under the hypotheses of Theorem \ref{thm: concentration alpha=1/2}, 
    \begin{equation}
        \sup_{t\geq 0} \int_0^\infty x^{3/2} f(t,x)dx < +\infty.
    \end{equation} 
    \label{lem: concentration alpha=1/2 uniform bounds}
\end{lem}

\begin{proof}
    The bound holds because $f(t,\cdot) \in \Lrm^1(\Rp)$ and $H(t) \leq H(0)$.
\end{proof}

\begin{lem}
    Assume the hypothesis of Theorem \ref{thm: concentration alpha=1/2}.
    Consider an increasing sequence $\{t_n\}_{n\geq 1}$ with $t_n\to+\infty$. 
    For $T>0$, set $f^n(t,\cdot) = f(t+t_n,\cdot)$ for $t\in [0,T]$ and $n\geq 1$. 
    We have that $\{f^n\}_{n\geq 1}$ is relatively sequentially compact in $\mathcal{C}([0,T],\mathcal{P}_1)$.
    \label{lem: concentration alpha=1/2 sous-suite compacite}
\end{lem}

\begin{proof} 
    The proof is similar to the proof of Lemma \ref{lem: concentration simple sous-suite compacite}.
\end{proof}

\begin{proof}[Proof of Theorem \ref{thm: concentration alpha=1/2}]
    It remains to identify the limit using the dissipation. From Lemma \ref{lem: concentration alpha=1/2 sous-suite compacite}, and 
    since the entropy functional $H$ is bounded from below and non-increasing, along a subsequence there exists a function 
    $\bar f$ which belongs to $\mathcal{C}([0,T],\mathcal{P}_1)$ such that
    \[ \lim_{n\to +\infty} \sup_{t\in[0,T]} W_1(f^n(t,\cdot),\bar f(t,\cdot)) = 0. \]
    Thus, for all $t\in [0,T]$, 
    \[ D(t) = \int_0^\infty \left(x^{1/2}-\lambda^{1/2}\right)x^{1/2}\bar f(t,x)dx = 0. \]
    This implies that the support of $\bar f(t,\cdot)$ is $\lambda$ and $0$, therefore a sum of Diracs of total mass 1, meaning
    $\theta \delta_0 + (1-\theta)\delta_\lambda$. It remains to determine $\theta$. 

    Denoting by $X(t; t_0, x_0)$ the characteristic curve associated with \eqref{eq: concetration alpha=1/2 equations edp}, we have,  using \cite[Lemma 4.9]{calvo_hingant_yvinec_initial-boundary_2021}, $X(t;0,0) > 0$ for all $t>0$, and so, for all $t_0 >0$ we have
    \[ \left\{ X(\cdot\,;t_0,x_0), \, \forall x_0>0 \right\} \supseteq \left\{ X(\cdot\,;0,x_0), \, \forall x_0\geq 0 \right\}. \]
    From the equation for the characteristics
    \[ X'(t;t_0,x_0) = X(t;t_0,x_0)^{1/2}\left(c(t)-X(t;t_0,x_0)^{1/2}\right) \]
    for $t_0>0, x_0>0$, we obtain, with $Y(t) = X(t;t_0,x_0)^{1/2}$, 
    \[ Y'(t) = \frac{1}{2}\left(c(t)-Y(t)\right). \] 
    By Lemma~\ref{lem: concentration alpha=1/2 c to sqrt lambda} we know that $c(t)\to\sqrt{\lambda}$ as $t\to +\infty$, and hence,
    \[ Y(t) = Y(0)e^{-t/2} + \frac{1}{2}\int_0^t e^{-(t-s)/2}c(s)ds \to \sqrt{\lambda}, \]
    which implies that all characteristics coming from the boundary $\{t=0\}$ converge to $\lambda$, meaning that $\theta=0$.

    The conclusion holds since the limit $\bar f = \delta_\lambda$ is uniquely defined for arbitrary sequences $\{t_n\}_{n\geq 1}$ from Lemma \ref{lem: concentration alpha=1/2 sous-suite compacite}.

    It remains to prove the speed at which $f$ goes to its limit. Let $Z(t) = Y(t)-\sqrt{\lambda}$, we have
    \[ Z'(t) = -\frac{1}{2}Z(t) + \frac{1}{2}(c(t)-\sqrt{\lambda}). \]
    Hence
    \[ |Z(t)| \leq e^{-t/2}|Z(0)| + \frac{1}{2}\int_0^t e^{-(t-s)/2}|c(s)-\lambda| ds. \]
    Then, again from Lemma \ref{lem: concentration alpha=1/2 c to sqrt lambda}, we obtain
    \[ |Y(t)-\sqrt{\lambda}| \leq |Y(0)-\sqrt{\lambda}|e^{-t/2} + \tilde K e^{-\gamma t}, \]
    thus, there exists a constant $C>0$ such that
    \[ |X(t)-\lambda| = |Y(t)-\sqrt{\lambda}|(Y(t)+\sqrt{\lambda}) \leq C(1+X(0))e^{-\gamma t}. \]
    From the pushforward identity
    \[ \int_0^\infty \psi(x)f(t,dx) = \int_0^\infty \psi(X(t;0,x))f^{\rm in}(dx) \text{ for all measurable }\psi, \]
    choosing $\psi(x)=|x-\lambda|$, we obtain
    \begin{align*} 
        W_1(f(t,\cdot),\delta_\lambda) 
        &= \int_0^\infty |x-\lambda|f(t,dx) = \int_0^\infty |X(t;0,x)-\lambda|f^{\rm in}(dx) \\
        &\leq C e^{-\gamma t}\int_0^\infty (1+x)f^{\rm in}(dx)
    \end{align*}
    Then, from Lemma \ref{lem: concentration alpha=1/2 uniform bounds} and since $\int_0^\infty f(t,dx) = 1$, there exists a positive constant, still denoted $C$, such that
    \[ W_1(f(t,\cdot),\delta_\lambda) \leq Ce^{-\gamma t}. \]
\end{proof}

\subsection{Case when \texorpdfstring{$a$}{} decreasing and bounded, and \texorpdfstring{$b$}{} increasing and unbounded} \label{sec: a decreasing and bounded}

In this section, we assume that
\begin{equation}
    a : [0,+\infty) \to [a_\infty,a(0)] \;\;\text{ is decreasing, with }\;\; 0\leq a_\infty < a(0) < +\infty,
\end{equation}
and
\begin{equation}
    0 \leq b(x) \leq K_b(1+x) \text{ for all } x\geq 0 \text{ and } b \text{ is increasing from } [0,+\infty) \text{ to } [0,+\infty),
\end{equation}
thus the ratio $\phi(x) := b(x)/a(x)$ is increasing.

Before stating the main theorem, we introduce some notations
\begin{equation}
    x_\infty := b^{-1}(\lambda), \ \ c_\infty := \phi(x_\infty) = \frac{b(x_\infty)}{a(x_\infty)}
    \;\;\text{ and }\;\; g(x) := \frac{\lambda}{a(x)} \;\;\text{ for all } x>0.
    \label{eq: concentration a decroissant def x_inf et c_inf}
\end{equation}

\begin{thm}
    Let $\lambda \geq 0$, $c^{\rm in} \in \left[ \frac{\lambda}{a(0)}, \frac{\lambda}{a_\infty} \right]$ positive and 
    $f^{\rm in} \in \Lrm^1(\Rp,(1+x)dx)$ a non-negative function such that  $\|f^{\rm in}\|_{\Lrm^1(\Rp)}=1$. 
    If
    \begin{equation}
        \int_0^\infty x^2f^{\rm in}(x)dx < +\infty,
    \end{equation}
    then, the solution $(f,c)$ of \eqref{eq: system} starting at $(f^{\rm in},c^{\rm in})$ satisfies
    \begin{equation}
        \left\{
        \begin{aligned}
            &\lim_{t\to + \infty} c(t) = c_\infty, \\
            &\lim_{t\to +\infty} W_1(f(t,\cdot),\delta_{x_\infty}) = 0.
        \end{aligned}
        \right.
    \end{equation}
    where $x_\infty$ and $c_\infty$ are defined in \eqref{eq: concentration a decroissant def x_inf et c_inf}.
    \label{thm: concentration a decroissant}
\end{thm}

The proof proceeds in several steps, and is again based on LaSalle's invariance principle,  however this time the argument is made on the whole system, the equation for $c$ is not closed. First, we prove some \emph{a priori} estimates in Lemma \ref{lem: concentration a decroissant a priori estimates}, that allow us to prove in Lemma~\ref{lem: concentration a decroissant entropy} that the entropy functional introduced in \eqref{eq: concentration a decroissant entropy} is a Lyapunov functional. This provides us uniform-in-time bounds, stated in Lemma \ref{lem: concentration a decroissant UIT bound}. Then, we establish compactness of the orbit in Lemma \ref{lem: concentration a decroissant sous-suite compacite}. Finally, we identify the $\omega-$limit set thanks to the Lyapunov dissipation.

\begin{rmk}
    We mention that the assumption regarding the initial condition $c^{\rm in}$ is purely technical and could be omitted; however, we have retained it for the sake of simplicity.
\end{rmk}

\begin{lem}
    Under hypotheses of Theorem \ref{thm: concentration a decroissant}, 
    \[ a_\infty \leq \int_0^\infty a(x)f(t,x)dx \leq a(0) \]
    and, if $c^{\rm in} \in \left[ \frac{\lambda}{a(0)}, \frac{\lambda}{a_\infty} \right]$, then for all $t\geq 0$,
    \[ c(t) \in \left[ \frac{\lambda}{a(0)}, \frac{\lambda}{a_\infty} \right]. \]
    \label{lem: concentration a decroissant a priori estimates}
\end{lem}

\begin{proof}
    The bounds on the $a^\text{th}-$moment of $f$ follows from the monotonicity of $a$ and the fact that the integral of $f$ is conserved and equal to $1$. Then, the bounds on $c$ are obtained by plugging those bounds in the equation for $c(\cdot)$ in \eqref{eq: system}.
\end{proof}

Following \cite{collet_goudon_vasseur_remarks_2002} we introduce an entropy functional defined along a solution $(f,c)$ of \eqref{eq: system} by 
\begin{equation}
    \left\{
    \begin{aligned}
        K(c) &= \int_0^c q(z)dz \\
        H(t) &= \int_0^\infty k(x)f(t,x)dx + K(c(t))
    \end{aligned}
    \right.
    \label{eq: concentration a decroissant entropy}
\end{equation}
where 
\begin{equation}
    k(x) = \frac{1}{2}(x-x_\infty)^2 \quad\text{ and }\quad q(z) = k'(g^{-1}(z)).
\end{equation}
This entropy functional is well-defined from the \textit{a priori} estimates on $c$ from 
Lemma~\ref{lem: concentration a decroissant a priori estimates}.

\begin{lem}
    Suppose that $c^{\rm in} \in \left[ \frac{\lambda}{a(0)}, \frac{\lambda}{a_\infty} \right]$.
    The entropy functional $H$, defined along a solution $(f,c)$ in \eqref{eq: concentration a decroissant entropy}, is non-increasing. Precisely, the entropy dissipation is given by
    \begin{multline}
        \frac{d}{dt}H(t) = \int_0^\infty a(x)(q(g(x))-q(c(t)))(c(t)-g(x))f(t,x)dx \\
        + \int_0^\infty a(x)k'(x)(g(x)-\phi(x))f(t,x)dx \leq 0.
        \label{eq: concentration a decroissant def dissipation}
    \end{multline}
    \label{lem: concentration a decroissant entropy}
\end{lem}

\begin{proof} Let $t\geq 0$, computing the derivative of $H$, we have
    \begin{align*}
        \frac{d}{dt}H(t) &= \int_0^\infty k'(x)a(x)(c(t)-\phi(x))f(t,x)dx + \lambda q(c(t)) 
        -q(c(t))\int_0^\infty a(x)c(t)f(t,x)dx \\
        &= \int_0^\infty k'(x)a(x)(g(x)-\phi(x))f(t,x)dx + \int_0^\infty k'(x)a(x)(c(t)-g(x))f(t,x)dx \\
        &~~~ +  \lambda q(c(t)) -q(c(t))\int_0^\infty a(x)c(t)f(t,x)dx \\
        &= \int_0^\infty k'(x)a(x)(g(x)-\phi(x))f(t,x)dx + \int_0^\infty (k'(x)-q(c(t)))a(x)(c(t)-g(x))f(t,x)dx \\
        &~~~ + q(c(t))\int_0^\infty a(x)(c(t)-g(x))f(t,x)dx +  \lambda q(c(t)) -q(c(t))\int_0^\infty a(x)c(t)f(t,x)dx \\
        &= \int_0^\infty k'(x)a(x)(g(x)-\phi(x))f(t,x)dx + \int_0^\infty (k'(x)-q(c(t)))a(x)(c(t)-g(x))f(t,x)dx \\
        &~~~ + q(c(t))\left(\lambda - \int_0^\infty a(x)g(x)f(t,x)dx\right)
    \end{align*}
    From $k'(x)=q(g(x))$, we have
    \begin{align*}
        \frac{d}{dt}H(t)
        &= \int_0^\infty k'(x)a(x)(g(x)-\phi(x))f(t,x)dx + \int_0^\infty (q(g(x))-q(c(t)))a(x)(c(t)-g(x))f(t,x)dx \\
        &~~~ + q(c(t))\left(\lambda - \int_0^\infty a(x)g(x)f(t,x)dx\right)
    \end{align*}
    From \eqref{eq: system boundary condition}, the condition on $\|f\|_{L^1}$ and the partial differential equation in \eqref{eq: system}, we have $\int_0^\infty f(t,x)dx = 1$, and therefore
    \begin{equation*}
        \int_0^\infty a(x)g(x)f(t,x)dx = \int_0^\infty \lambda f(t,x)dx = \lambda,
    \end{equation*}
    which implies that
    \begin{equation*}
        \frac{d}{dt}H(t) =  \int_0^\infty\!\!\!\! k'(x)a(x)(g(x)-\phi(x))f(t,x)dx + \int_0^\infty \!\!\!\!a(x)(q(g(x))-q(c(t)))(c(t)-g(x))f(t,x)dx.
    \end{equation*}
    From the definitions of $g$ and $k$, the function $q$ is non-decreasing, which implies that the second integral in non-positive, and from $k'(x) = x-x_\infty = x - b^{-1}(\lambda)$ and the hypotheses on $a$, $b$ and $\phi$ the integrand function in the first integral is equal to $(x-b^{-1}(\lambda))(\lambda-b(x))$, hence the first integral is also non-positive, which implies \eqref{eq: concentration a decroissant def dissipation}.
\end{proof}

\begin{lem}
    Under hypotheses of Theorem \ref{thm: concentration a decroissant}, 
    \begin{equation}
        \sup_{t\geq 0}\int_0^\infty x^2 f(t,x)dx < \infty
        \label{eq: concentration a decroissant UIT bound M_2}
    \end{equation}
    and
    \begin{equation}
        \sup_{t\geq 0} (|c(t)|+|c'(t)|) < \infty.
        \label{eq: concentration a decroissant UIT bound c et c'}
    \end{equation}
    \label{lem: concentration a decroissant UIT bound}
\end{lem}

\begin{proof}
    The first bound \eqref{eq: concentration a decroissant UIT bound M_2} holds because 
    $\sup_{t\geq 0}\int_0^\infty f(t,x)dx = 1$ and $H(t)\leq H(0)$.
    The second is straightforward from the equation on $c$ and the latter uniform-in-time bounds.
\end{proof}

\begin{lem}
    Assume the hypothesis of Theorem \ref{thm: concentration a decroissant}.
    Consider an increasing sequence $\{t_n\}_{n\geq 1}$ with $t_n\to+\infty$. 
    For $T>0$, set $f^n(t,\cdot) = f(t+t_n,\cdot)$ and $c^n(t):= c(t+t_n)$ for $t\in [0,T]$ and $n\geq 1$. 
    We have that $\{f^n\}_{n\geq 1}$ is relatively sequentially compact in $\mathcal{C}([0,T],\mathcal{P}_1)$, and 
    $\{c^n\}_{n\geq 1}$ in $\mathcal{C}([0,T],\Rp)$.
    \label{lem: concentration a decroissant sous-suite compacite}
\end{lem}

\begin{proof}
    The Arzelà-Ascoli theorem with Lemma \ref{lem: concentration a decroissant UIT bound} entails compactness of $\{c^n\}_{n\geq 1}$. We apply a second time the Arzelà-Ascoli theorem, exactly as in the proof of Lemma \ref{lem: concentration simple sous-suite compacite} or Lemma \ref{lem: concentration alpha=1/2 sous-suite compacite} to obtain compactness of $\{f^n\}_{n\geq 1}$.
\end{proof}

\begin{proof}[Proof of Theorem \ref{thm: concentration a decroissant}]
    The final stage of the proof proceeds by identification in the dissipation. From Lemma \ref{lem: concentration a decroissant sous-suite compacite} and since the entropy functional is non-negative and non-increasing, along a subsequence there exists a couple $(\bar f,\bar c)$ 
    belonging to $\mathcal{C}([0,T],\mathcal{P}_1)\times\mathcal{C}([0,T],\Rp)$ such that
    \[ \lim_{n\to +\infty} \sup_{t\in[0,T]} W_1(f^n_t,\bar f_t) = 0 \text{ and }
    \lim_{n\to+\infty} \sup_{t\in[0,T]} |c^n(t)-\bar c(t)| = 0, \]
    and thus for all $t\in [0,T]$,
    \[ \int_0^\infty [ k'(x)a(x)(g(x)-\phi(x)) + (q(g(x))-q(\bar c(t)))a(x)(\bar c(t)-g(x)) ]\bar f_t(dx) = 0. \] 
    In the latter both integrands are non-negative, with the first we conclude that the support of $\bar f_t$ is $x_\infty$, hence a Dirac of mass $1$, and with the second term and the previous observation, $\bar c(t) = g(x_\infty)$. The conclusion holds since the limit is uniquely defined for arbitrary sequence $\{t_n\}_{n\geq 1}$.
\end{proof}

\subsection{Case with \texorpdfstring{$a(x)=x^\alpha$ and $b(x)=x^\beta$ with $\alpha<\beta$}{}} \label{sec: conj a=xalpha b=xbeta}

A natural generalization of the cases~\ref{sec: a=1 b=xbeta} and \ref{sec: a=x1/2 b=x} lead us to consider the following problem.
Let $\lambda \geq 0$ and $\alpha, \beta\in (0,1]$ with $\alpha<\beta$. The system \eqref{eq: system} reads as follows:
\begin{equation}
    \begin{cases*}
        \partial_t f(t,x) + \partial_x((x^\alpha c(t)-x^\beta)f(t,x)) = 0, & $t>0$,\, $x>0$, \\
        \displaystyle\lim_{x\to 0} \, (x^\alpha c(t)-x^\beta)f(t,x) = 0, & t>0,  \\
        \displaystyle c'(t) = \lambda - c(t)\int_0^\infty x^\alpha f(t,x)dx, & $t>0$.
    \end{cases*}\label{eq: equation of conj 2.17}
\end{equation}

We expect that, also in this case, we have a phenomenon of long-time concentration of the distribution $f$
and convergence of $c$ to a positive value. This is stated in the following
\begin{conj}
    Let $\lambda\geq 0$, $c^{\rm in}>0$ and $f^{\rm in} \in \Lrm^1(\Rp,(1+x)dx)$ a non-negative function such that 
    $\|f^{\rm in}\|_{\Lrm^1(\Rp)}=1$.
    If
    \[ \int_0^\infty x^{\alpha+1} f^{\rm in}(x)dx <+\infty, \] 
    then, the solution $(f,c)$ of \eqref{eq: equation of conj 2.17} starting at $(f^{\rm in},c^{\rm in})$ satisfies
    \begin{equation*}
        \left\{
        \begin{aligned}
            &\lim_{t\to+\infty} c(t) = c_\infty, \\
            &\lim_{n\to+\infty} W_1(f(t,\cdot),\delta_{x_\infty}) = 0,
        \end{aligned}
        \right.
    \end{equation*}
    with
    \[ x_\infty = \lambda^{1/\beta} \text{ and } c_\infty = \lambda^{(\beta-\alpha)/\beta}. \]
    \label{conj: concentration power laws}
\end{conj}

\begin{figure}
    \centering
    \includegraphics[width=\textwidth]{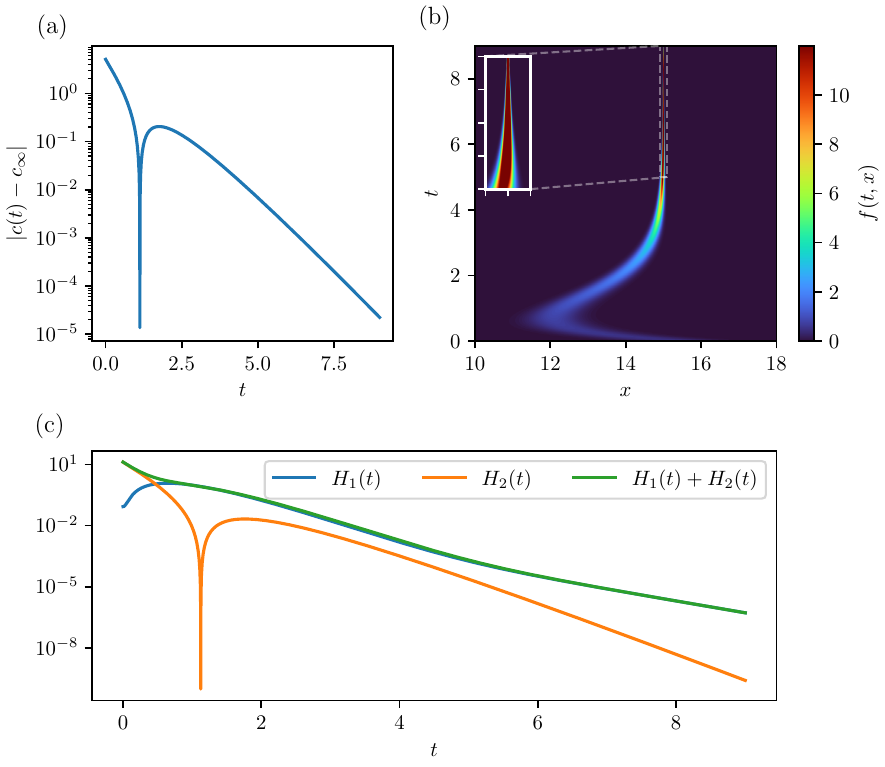}
    \caption{Illustration of Conjecture \ref{conj: concentration power laws}. Parameters of the simulation: $a(x)=x^{1/3}$, $b(x)=x$ and $\lambda=15$. $(\textrm{a})$ Convergence in $L^\infty$ norm of $c(t)$ in log-scale. $(\textrm{b})$ Heat map of the dynamical behaviour of the distribution $f(t,x)$: concentration towards $\delta_{x_\infty}$. $(\textrm{c})$ Entropy functional \eqref{eq: conj entropy}, which is decreasing in the simulation.}
    \label{fig: concentration conjecture}
\end{figure}

\begin{rmk}
    We illustrate Conjecture \ref{conj: concentration power laws} in Figure \ref{fig: concentration conjecture}. 
The numerical simulations suggest that the entropy functional defined in \eqref{eq: conj entropy} is decreasing over time. In particular, the two terms appear to compensate for each other: when one increases, the other decreases, indicating that both terms are necessary to capture the overall dissipative behaviour. We also observe that the entropy \(H\) is monotonically decreasing in all the numerical experiments we have conducted. However, we have not been able to establish this monotonicity analytically.
    For the numerical simulation, we choose
    $a(x)=x^{1/3}$, $b(x)=x$ and $\lambda=15$. In Figure \ref{fig: concentration conjecture}$(\textrm{c})$, we plot an entropy functional $H$, defined as follows:
    \begin{equation}
        H(t) := \int_0^\infty k(x)f(t,x)dx + \Psi(c(t)) = H_1(t) + H_2(t)
        \label{eq: conj entropy}
    \end{equation}
    with
    \[ k(x) = \int_{x_\infty}^x (y^{\beta-\alpha}-c_\infty)dy \geq 0,
    \text{ and } \Psi(c) = \frac{1}{2}(c-c_\infty)^2.\]
    We mention that in every numerical simulations, the entropy functional is a Lyapunov functional, however we are not able to prove it.
\end{rmk}

\section{Shift and dilatation of the data: presence of a damped oscillatory behaviour} \label{secII: shift}

In this section, we consider two pairs of coefficients $a(x)$ and $b(x)$ for which $\phi$ is constant. This is one example of a situation where neither of the processes under consideration (coagulation or fragmentation) dominates the other, in both cases, we show that the dynamics reduce to a shift and dilation of the initial distribution. Moreover, when the monomer injection rate is sufficiently small, the system exhibits damped oscillations. In both cases, the proof relies on the closure of the ODE on $c(t)$, and then study its asymptotic behaviour.

\subsection{Case with \texorpdfstring{$a(x)= ax$ and $b(x)=bx$}{}} \label{sec: shift simple}

Let $\lambda \geq 0$, $a,b>0$, the system \eqref{eq: system} rewrites as follows:
\begin{equation}
    \begin{cases}
        \partial_t f(t,x) + \partial_x(x(ac(t)-b)f(t,x)) = 0, & t>0, \, x>0, \\
        \displaystyle c'(t) = \lambda - a c(t)\int_0^\infty x f(t,x)dx, & t>0.
    \end{cases}\label{eq: ax bx}
\end{equation}

\begin{rmk}
    Note that no boundary condition is needed this time since the flux is 0 in $x=0$ without singularity.
\end{rmk}

\begin{thm}
    Let $\lambda\geq 0$, $c^{\rm in}>0$ and $f^{\rm in} \in \Lrm^1(\Rp,(1+x)dx)$ a non-negative function such that 
    $\|f^{\rm in}\|_{\Lrm^1(\Rp)}=1$ and $\|f^{\rm in}\|_{\Lrm^1(\Rp,xdx)}=:\rho$. Then, the solution $(f,c)$of \eqref{eq: ax bx} 
starting at $(f^{\rm in},c^{\rm in})$ satisfies
    \begin{equation*}
        c(t) \xrightarrow[t\to +\infty]{} \frac{b}{a}
    \end{equation*}
    and
    \begin{equation*}
        f(t,x) \xrightarrow[t\to+\infty]{} \frac{b\rho}{\lambda}f^{\rm in}\left(\frac{b\rho}{\lambda}x\right).
    \end{equation*}
    Moreover, if \,$0 < \lambda  < 4\frac{b^2}{a}$, then the system exhibit a damped oscillatory behaviour. 
    \label{thm: shift simple+}
\end{thm}

\begin{figure}
    \centering
    \includegraphics[width=\textwidth]{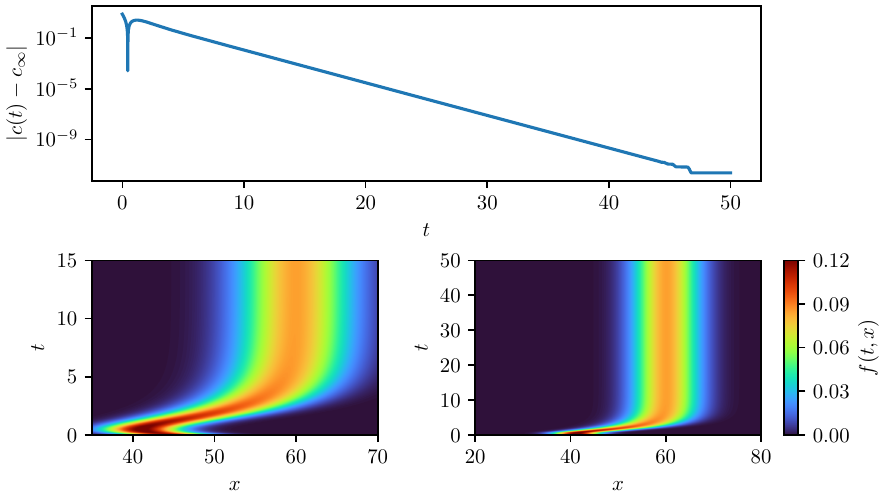}
    \caption{Illustration of Theorem \ref{thm: shift simple+} in the non-oscillatory regime. $a=0.0625$, $b=0.5$ and $\lambda=30$.
    (Top) Convergence in $L^\infty$ norm of $c(t)$ in log-scale. (Bottom Right) Heat map of the dynamical behaviour of the distribution $f(t,x)$. (Bottom Left) Zoom on the distribution $f(t,x)$.}
    \label{fig: shift simple non-osci}
\end{figure}

\begin{figure}
    \centering
    \includegraphics[width=\textwidth]{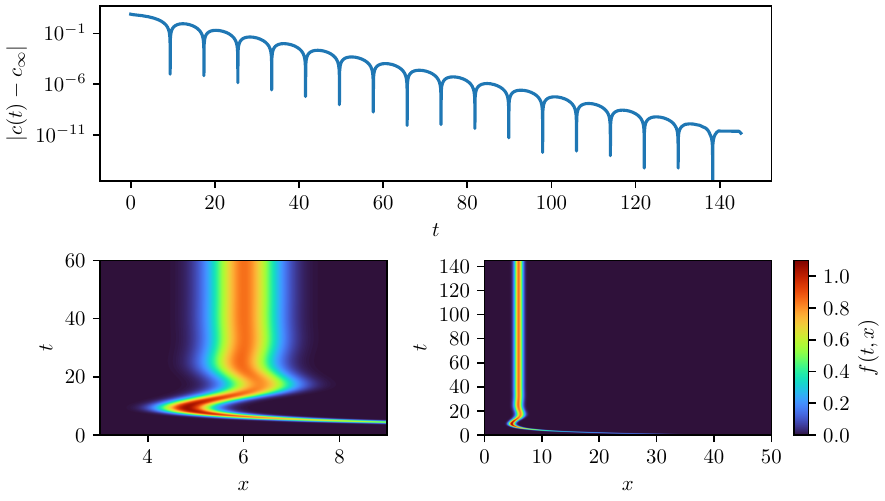}
    \caption{Illustration of Theorem \ref{thm: shift simple+} in the oscillatory regime. $a=0.0625$, $b=0.5$ and $\lambda=3$.
    (Top) Convergence in $L^\infty$ norm of $c(t)$ in log-scale. (Bottom Right) Heat map of the dynamical behaviour of the distribution $f(t,x)$. (Bottom Left) Zoom on the distribution $f(t,x)$, oscillations of the distribution appear. }
    \label{fig: shift simple osci}
\end{figure}

\begin{rmk}
    We illustrate Theorem \ref{thm: shift simple+} numerically in Figures~\ref{fig: shift simple non-osci} 
    and~\ref{fig: shift simple osci}. The non-oscillatory and damped oscillatory regimes are shown in 
    Figures~\ref{fig: shift simple non-osci} and \ref{fig: shift simple osci}, respectively. 
    The simulations were performed using a standard hyperbolic scheme.
\end{rmk}

The key observation is that the evolution equation for the first moment of $f$ can be solved independently of either $f$ or any moment of $f$, which entails the possibility of closing the equation for $c$, similarly to what was done in sections \ref{sec: a=1 b=xbeta} and \ref{sec: a=x1/2 b=x}.
In fact, multiplying the first equation in \eqref{eq: ax bx} by $x$ and integrating over $\Rp,$ we obtain a linear ordinary differential equation for the integral $\int_0^\infty xf(t,x)dx$ which can be solved and whose solution can be plugged into the equation for $c$ to get
\begin{equation}
    c'(t) = \lambda - a\rho c(t)\exp\Bigl(\int_0^t \bigl(ac(s)-b\bigr) ds \Bigr).
    \label{eq: shift simple equation c}
\end{equation}
The proof of Theorem \ref{thm: shift simple+} follows entirely from Lemma \ref{lem: shift simple c to b/a} below, where we study the long-time behaviour of $c$ by rewriting equation \eqref{eq: shift simple equation c} as a system that we can relate to the classical Lotka-Volterra system, via an appropriate change of variables, and studying the resulting system \eqref{eq: shift simple system c} using a Lyapunov function suggested by what is known about Lotka-Volterra systems. The limit on $f$ follows immediately from the formula for the characteristics.

The following result, whose proof is elementary, will be useful in what follows.
\begin{lem}
    Let $\alpha>0.$ The function $g_\alpha(\cdot):\Rp\to\R$ defined by $g_\alpha(x)=(x-\alpha) -\alpha\bigl(\ln x-\ln \alpha\bigr)$
    is non-negative and has a unique minimum at $x=\alpha$ where it is equal to zero.\label{lem: g}
\end{lem}

The following lemma is central to the proof of Theorem \ref{thm: shift simple+}.

\begin{lem}
    Under hypotheses of Theorem \ref{thm: shift simple+}, we have
    \begin{equation}
        \left\{
        \begin{aligned}
            c(t) &\xrightarrow[t\to+\infty]{} \frac{b}{a}, \\
            \int_0^t (ac(s)-b) ds &\xrightarrow[t\to+\infty]{} \ln\left(\frac{\lambda}{b\rho}\right).
        \end{aligned}
        \right.
    \end{equation}
    \label{lem: shift simple c to b/a}
\end{lem}

\begin{proof}
    Let $I(t)=\int_0^t (ac(s)-b) ds$, so that $I'(t)=ac(t)-b$, and thus equation \eqref{eq: shift simple equation c} is equivalent to the system
    \begin{equation*}
        \left\{
        \begin{aligned}
            c'(t) &= \lambda - a\rho c(t)\exp(I(t)) \\
            I'(t) &= ac(t)-b
        \end{aligned}
        \right.
    \end{equation*}
    Considering $u(t) = (a\rho/\lambda)e^{I(t)}$ we obtain the system
    \begin{equation}
        \left\{
        \begin{aligned}
            c'(t) &= \lambda(1-c(t)u(t)) \\
            u'(t) &= (ac(t)-b)u(t)
        \end{aligned}
        \right.
        \label{eq: shift simple system c}
    \end{equation}
   Somewhat surprisingly, we observe that \eqref{eq: shift simple system c} is similar to the classical Lotka-Volterra predator-prey system. This observation suggests that we look for a Lyapunov functional akin to those used in the Lotka-Volterra studies.
    For $(c,u)$ a solution of \eqref{eq: shift simple system c} consider the functional defined by 
    \[
    V(t) = a g_{b/a}(c(t)) + \lambda g_{a/b}(u(t)),
    \]
    where $g$ is the function in Lemma~\ref{lem: g}. Then $V(t) \geq 0$ and its absolute minimum is attained
    at $(c(t), u(t)) \equiv \bigl(\frac{b}{a}, \frac{a}{b}\bigr)$. Furthermore
    \begin{align*}
        V'(t) &= a\lambda \left(1-\frac{b}{ac(t)}\right)(1-c(t)u(t)) + \lambda\left(1-\frac{a}{bu(t)}\right)u(t)(ac(t)-b) \\
        &= \lambda (ac(t)-b) \left(\frac{1-c(t)u(t)}{c(t)}+\frac{bu(t)-a}{b}\right) \\
        &= - \frac{\lambda}{b} \frac{(ac(t)-b)^2}{c(t)} \leq 0
    \end{align*}
    and thus $V$ is a Lyapunov functional for \eqref{eq: shift simple system c}. Hence, by LaSalle's invariance principle, we conclude that the solutions of \eqref{eq: shift simple system c} converge to the point minimizing $V$:
    \begin{equation*}
        V'(t) = 0 
        \iff
        c = b/a
        \iff
        \left\{
        \begin{aligned}
            c &= b/a \\
            u &= a/b
        \end{aligned}
        \right. 
        \iff 
        \left\{
        \begin{aligned}
            c &= b/a \\
            I &= \ln(\lambda/(b\rho)),
        \end{aligned}
        \right. 
    \end{equation*}
    which proves the result.
\end{proof}

\begin{proof}[Proof of Theorem \ref{thm: shift simple+}]
    Recalling the characteristics' equation, 
    \begin{equation*}
        \left\{
        \begin{aligned}
            X'(s;t,x) &= X(s;t,x)(ac(s)-b) \\
            X(t;t,x) &= x
        \end{aligned}
        \right.
    \end{equation*}
    and using the  method of characteristics we obtain
    \begin{equation*}
        f(t,x) = f(t,X(t;t,x)) = f^{\rm in}\left(x e^{\int_0^t (ac(s)-b) ds}\right)e^{-\int_0^t (ac(s)-b) ds}.
    \end{equation*}
    However, from Lemma \ref{lem: shift simple c to b/a} we have that $\int_0^t (ac(s)-b) ds \to \ln(\lambda/(b\rho))$,
    therefore
    \begin{equation*}
        f(t,x) \xrightarrow[t\to+\infty]{} \frac{b\rho}{\lambda}f^{\rm in}\left(\frac{b\rho}{\lambda}x\right).
    \end{equation*}

    In order to prove the damped oscillatory behaviour, we recall that \eqref{eq: shift simple system c} has a stationary solution $(c_\infty,u_\infty) = \left(\frac{b}{a},\frac{a}{b}\right)$. Centring the variables in $(c_\infty,u_\infty)$ we have, for the new variables $\tilde c := c-c_\infty$, $\tilde u := u-u_\infty$, the following system equivalent to \eqref{eq: shift simple system c}
    \begin{equation}
        \frac{d}{dt}
        \begin{pNiceMatrix}
            \tilde c \\
            \tilde u \\
        \end{pNiceMatrix}
        =
        \underbrace{\begin{pNiceMatrix}
            -\lambda\frac{a}{b} & -\lambda\frac{b}{a} \\
            \frac{a^2}{b} & 0 \\
        \end{pNiceMatrix}}_{:= A}
        \begin{pNiceMatrix}
            \tilde c \\
            \tilde u \\
        \end{pNiceMatrix}
        + \tilde c\tilde u
            \begin{pNiceMatrix}
            -\lambda \\
            a \\
        \end{pNiceMatrix}.
    \end{equation}
    The eigenvalues of $A$ are 
    \begin{equation*}
        \mu_\pm = -\frac{\lambda a}{2b} \left(1 \pm \sqrt{1-\frac{4b^2}{\lambda a}}\right)
    \end{equation*}
    and, thus, an oscillatory (damped) behaviour of the solutions occur whenever the fragmentation rate dominates the input rate of monomers $\lambda$, in the sense $0 < \lambda  < 4\frac{b^2}{a}$.
\end{proof}

\subsection{Case with \texorpdfstring{$a(x)= a\sqrt{2x}$ and $b(x)=b\sqrt{2x}$}{}} \label{sec: shift simple+}

Let $\lambda \geq 0$, $a(x)= a\sqrt{2x}$ and $b(x)=b\sqrt{2x}$, with $a, b >0$. System \eqref{eq: system} becomes
\begin{equation}
    \begin{cases}
        \partial_t f(t,x) + \partial_x(\sqrt{2x}(ac(t)-b)f(t,x)) = 0, & t>0, \, x>0, \\
        \displaystyle \lim_{x\to 0}\sqrt{2x}(ac(t)-b)f(t,x) = 0, & t>0, \\
        \displaystyle c'(t) = \lambda - a c(t)\int_0^\infty \sqrt{2x} f(t,x)dx, & t>0.
    \end{cases}\label{eq: sqrt2x}
\end{equation}

\begin{rmk}
    Note that a boundary condition is needed since the flux in $x=0$ is equal to 0, but it is singular in 0.
\end{rmk}

\begin{thm}
    Let $\lambda\geq 0$, $c^{\rm in}>0$ and $f^{\rm in} \in \Lrm^1(\Rp,(1+x)dx)$ a non-negative function such that 
    $\|f^{\rm in}\|_{\Lrm^1(\Rp)}=1$ and $\|f^{\rm in}\|_{\Lrm^1(\Rp,\sqrt{2x}dx)}=\rho_{sq}$. Then, the solution $(f,c)$ starting at 
    $(f^{\rm in},c^{\rm in})$ satisfies
    \begin{equation*}
        c(t) \xrightarrow[t\to +\infty]{} \frac{b}{a}
    \end{equation*}
    and
    \begin{equation*}
        f(t,x) \xrightarrow[t\to+\infty]{} 
        f^{\rm in}\left(\frac{1}{2}\left(\sqrt{2x}-\frac{\lambda}{b}+\rho_{sq}\right)^2\right)
        \exp\left(-\int_0^\infty \frac{ac(s)-b}{\sqrt{2x}-\frac{\lambda}{b}+\rho_{sq}+\int_0^s (ac(\sigma)-b)d\sigma}ds\right).
    \end{equation*}
    Moreover, if $0 < \lambda  < 2\sqrt{\frac{b^3}{a}}$, then the system exhibit a damped oscillatory behaviour.
    \label{thm: shift sq+}
\end{thm}

The key observation is the evolution equation for the $\sqrt{2x}-$moment of $f$ can be solved independently of either $f$ or any moment of $f$, which entails a closed equation on $c$, that is: multiplying the first equation in \eqref{eq: sqrt2x} by $\sqrt{2x}$ and integrating over $\Rp,$ we obtain a linear ordinary differential equation for the integral $\int_0^\infty \sqrt{2x}f(t,x)dx$ which can be solved and whose solution, being plugged into the equation for $c$, gives
\begin{equation}
    c'(t) = \lambda - ac(t)\left( \rho_{sq}+\int_0^t (ac(s)-b) ds \right).
    \label{eq: shift sq equation c}
\end{equation}

The proof of Theorem \ref{thm: shift simple+} follows entirely from the following Lemma \ref{lem: shift sq c to b/a}. In this lemma, we study the long-time behaviour of $c$ by rewriting equation \eqref{eq: shift sq equation c} as a system that we can relate to the classical Lotka-Volterra system, via an appropriate change of variables, and studying the resulting system \eqref{eq: shift sq system c} using a Lyapunov function suggested by what is known about Lotka-Volterra systems. The limit on $f$ follows immediately from the method of characteristics.

\begin{lem}
    Under the hypotheses of Theorem \ref{thm: shift sq+}, we have
    \begin{equation}
        \left\{
        \begin{aligned}
            c(t) &\xrightarrow[t\to+\infty]{} \frac{b}{a}, \\
            \int_0^t (ac(s)-b) ds &\xrightarrow[t\to+\infty]{} \frac{\lambda}{b}-\rho_{sq}.
        \end{aligned}
        \right.
    \end{equation}
    \label{lem: shift sq c to b/a}
\end{lem}

\begin{proof}
    The proof follows the idea of Lemma~\ref{lem: shift simple c to b/a}.
    Defining $J(t) = \rho_{sq}+\int_0^t (ac(s)-b) ds$, equation \eqref{eq: shift sq equation c} is equivalent to the system
    \begin{equation}
        \left\{
        \begin{aligned}
            c'(t) &= \lambda - ac(t)J(t) \\
            J'(t) &= ac(t)-b
        \end{aligned}
        \right.
        \label{eq: shift sq system c}
    \end{equation}
    Similarly to what occurred in the proof of Lemma~\ref{lem: shift simple c to b/a}, system  \eqref{eq: shift sq system c}  is analogous to a Lotka-Volterra system. This analogy suggests we consider the functional
    \[ V(t) = g_{b/a}(c(t)) + \frac{1}{2}\left(J(t)-\frac{\lambda}{b}\right)^2 \]
    with $g_{b/a}$ being the function in Lemma~\ref{lem: g}. Then $V(t) \geq 0$ and its absolute minimum is equal to zero and is attained at $(c(t), J(t)) \equiv \bigl(\frac{b}{a}, \frac{\lambda}{b}\bigr)$. Observe that this point is the only equilibrium solution of \eqref{eq: shift sq system c}. Furthermore, along solutions $(c(t), J(t))$ of \eqref{eq: shift sq system c} we have
    \[ V'(t) = - a\frac{\lambda}{b} \frac{\left(c(t)-\frac{b}{a}\right)^2}{c(t)} \leq 0, \]
    and the LaSalle's invariance principle implies the conclusion.
\end{proof}

\begin{proof}[Proof of Theorem \ref{thm: shift sq+}]
    Consider the characteristics' equation
    \begin{equation*}
        \left\{
        \begin{aligned}
            X'(s;t,x) &= \sqrt{2X(s;t,x)}(ac(s)-b) \\
            X(t;t,x) &= x
        \end{aligned}
        \right.
    \end{equation*}
    for $t\geq0$ and $x\geq0$. More details on the characteristics starting at $t=0$ and $x=0$ can be found in \cite{calvo_hingant_yvinec_initial-boundary_2021} and in Section \ref{sec: a=x1/2 b=x}. 
    Then, using the method of characteristics, we obtain
    \begin{multline*}
        f(t,x) = f(t,X(t;t,x)) \\
        = f^{\rm in}\left(\frac{1}{2}\left(\sqrt{2x}-\int_0^t (ac(s)-b)ds\right)^2\right) 
        \exp\left(-\int_0^\infty \frac{ac(s)-b}{\sqrt{2x}-\frac{\lambda}{b}+\rho_{sq}+\int_0^s (ac(\sigma)-b)d\sigma}ds\right)
    \end{multline*}
    However, from Lemma \ref{lem: shift sq c to b/a} we have that $\int_0^t (ac(s)-b) ds \to \lambda/b-\rho_{sq}$,
    therefore we obtain the desired result.

    In order to prove the damped oscillatory behaviour, we proceed as in the proof of Lemma~\ref{thm: shift simple+}. Centring the variables in the equilibrium $(c_\infty,J_\infty)=\left(\frac{b}{a},\frac{\lambda}{b}\right)$ we have, for the new variables $\tilde c := c-c_\infty$, $\tilde J := J-J_\infty$, the following system equivalent to \eqref{eq: shift sq system c}
    \begin{equation}
        \frac{d}{dt}
        \begin{pNiceMatrix}
            \tilde c \\
            \tilde J \\
        \end{pNiceMatrix}
        =
        \underbrace{\begin{pNiceMatrix}
            -\lambda\frac{a}{b} & -b \\
            a & 0 \\
        \end{pNiceMatrix}}_{:= A}
        \begin{pNiceMatrix}
            \tilde c \\
            \tilde J \\
        \end{pNiceMatrix}
        + \tilde c\tilde J
            \begin{pNiceMatrix}
            -a \\
            0 \\
        \end{pNiceMatrix}.
    \end{equation}
    The eigenvalues of $A$ are 
    \begin{equation*}
        \mu_\pm = -\frac{\lambda a}{2b} \pm \frac{a}{2b}\sqrt{\lambda^2 - 4\frac{b^3}{a}}
    \end{equation*}
    and, thus, an oscillatory (damped) behaviour of the solutions occur whenever the fragmentation rate dominates the input rate of 
    monomers, $\lambda$, in the following sense $0 < \lambda  < 2\sqrt{\frac{b^3}{a}}$.
\end{proof}

\section{\texorpdfstring{$\lambda$ vs $b(x)$}{}: a radical change of behaviour} \label{secIII: b vs lambda}

The aim of this section is to highlight what happens when $b$ is bounded either from above or from below, and when $\lambda$ is either bigger than the upper bound or lower than the lower bound, because in all previous cases, the concentration happens at the solution of $b(x)=\lambda$, but what if no solution exist to this equation? \\
In the case $\phi(x)=\frac{b(x)}{a(x)}$ is an increasing function, when the distribution concentrates, we address this question through two examples, presented in Sections \ref{sec: change behaviour concentration b bounded above} and \ref{sec: change behaviour concentration b bounded below}. We mention that in Section \ref{sec: change behaviour concentration b bounded below} we consider a slightly different system than \eqref{eq: system}, in which we consider the quasi-stationary approach for the equation for $c$, obtaining an algebraic equation instead of an ODE. 
 In the case $\phi(x)=\frac{b(x)}{a(x)}$ is a constant function, we address partly this question through one example, presented in Section \ref{sec: change behaviour concnetration shift}.

\subsection{\texorpdfstring{Case when $a$ decreasing, $b$ increasing, both bounded}{}} \label{sec: change behaviour concentration b bounded above}

In this section, we assume that
\begin{equation}
    a : [0,+\infty) \to [a_\infty,a(0)] \text{ is decreasing}, \text{ with } 0\leq a_\infty < a(0) < +\infty,
\end{equation}
and
\begin{equation}
    0\leq b(x) \leq b_\infty < +\infty \text{ for all } x\geq 0, \ b(0)=0 \text{ and } b \text{ is increasing},
\end{equation}
and so
\begin{equation}
    \phi(x) := \frac{b(x)}{a(x)} \text{ for all } x\geq 0 \text{ is increasing}.
\end{equation}

Let $\lambda\geq 0$, the system \eqref{eq: system} reads as follows:
\begin{equation}
    \begin{cases}
        \partial_t f(t,x) + \partial_x((a(x)c(t)-b(x))f(t,x)) = 0, & t>0, \, x>0, \\
        (a(0)c(t)-b(0))f(t,0) = 0, & t>0, \\
        \displaystyle c'(t) = \lambda - c(t)\int_0^\infty a(x) f(t,x)dx, & t>0.
    \end{cases}\label{eq:adec binc}
\end{equation}

In this first example, analogous to Section \ref{sec: a decreasing and bounded} but with $b$ bounded, we address, in the second half of Theorem \ref{thm: concentration a decroissant b borne}, one part of the question raised before which was ``what if there exists no solution to $b(x)=\lambda$?''.

\begin{thm}
    Let $\lambda \geq 0$, $c^{\rm in} >0$ and 
    $f^{\rm in} \in \Lrm^1(\Rp,(1+x)dx)$ a non-negative function such that  $\|f^{\rm in}\|_{\Lrm^1(\Rp)}=1$. 
    If
    \begin{equation}
        \int_0^\infty x^2f^{\rm in}(x)dx < +\infty,
    \end{equation}
    then, the solution $(f,c)$ of \eqref{eq:adec binc} starting at $(f^{\rm in},c^{\rm in})$ satisfies
    \begin{enumerate}[label=(\roman*)]
        \item if $\lambda < b_\infty$ and $c^{\rm in} \in \left[ \frac{\lambda}{a(0)}, \frac{\lambda}{a_\infty} \right]$, 
        then
        \begin{equation}
            \left\{
            \begin{aligned}
                &\lim_{t\to + \infty} c(t) = c_\infty, \\
                &\lim_{t\to +\infty} W_1(f(t,\cdot),\delta_{x_\infty}) = 0,
            \end{aligned}
            \right.
        \end{equation}
        where
        \[ x_\infty := b^{-1}(\lambda) \text{ and } c_\infty := \phi(x_\infty) = \frac{\lambda}{a(x_\infty)}, \] 
        \item if $\lambda > b_\infty \frac{a(0)}{a_\infty} \geq b_\infty$ with $a_\infty>0$, then
        \begin{equation}
            \left\{
            \begin{aligned}
                &\lim_{t\to + \infty} c(t) = c_\infty, \\
                & f(t) \xrightharpoonup{}0 \quad  \text{\rm vaguely in}\;\; [0,+\infty),
            \end{aligned}
            \right.
        \end{equation}
        where 
        \[ c_\infty := \lim_{x\to +\infty} \frac{\lambda}{a(x)} = \frac{\lambda}{a_\infty}. \] 
    \end{enumerate}
    \label{thm: concentration a decroissant b borne}
\end{thm}

The proof of part \emph{(i)} of Theorem \ref{thm: concentration a decroissant b borne} is exactly the same as the proof of Theorem \ref{thm: concentration a decroissant}, here we only give the proof of part \emph{(ii)}.

\begin{lem}
    Under hypotheses of Theorem \ref{thm: concentration a decroissant b borne} $(ii)$, 
    \[ \liminf_{t\to +\infty} c(t) \geq \frac{\lambda}{a(0)}. \]
    \label{lem: concentration a decroissant b borne liminf c}
\end{lem}

\begin{proof}
    Since $a$ is bounded from above by $a(0)$, and from the boundary condition the integral of $f$ is preserved, we have
    \[ c'(t) \geq  \lambda - a(0)c(t), \]
    which entails the result.
\end{proof}

\begin{lem}
    Under hypotheses of Theorem \ref{thm: concentration a decroissant b borne} $(ii)$, the characteristics escape to infinity, i.e.
    \[ X(t;0,x_0) \xrightarrow[t\to+\infty]{} +\infty, \text{ for all } x_0\geq 0. \]
    \label{lem: concentration a decroissant b borne espace characteristics}
\end{lem}

\begin{proof}
    Since $a$ is non-increasing and $b$ is increasing, we have
    \[ a(x)c(t)-b(x) \geq a_\infty c(t)-b_\infty, \]
    thus from Lemma \ref{lem: concentration a decroissant b borne liminf c}, we obtain
    \[ \liminf_{t\to+\infty}\inf_{x\in\Rp} (a(x)c(t)-b(x)) \geq a_\infty \frac{\lambda}{a(0)}-b_\infty. \]
    Then, from the hypotheses, there exists $\delta >0$ and $t_\delta>0$ such that
    \[ a(x)c(t)-b(x) \geq \delta >0 \text{ for all } x\in\Rp, \ t\geq t_\delta. \]

    From the characteristics' equation
    \[ X'(t;x_0) = a(X(t;x_0))c(t)-b(X(t;x_0)) \]
    and the previous observation, for all $t\geq t_\delta$, $X'(t;x_0) \geq \delta$, which entails the result.
\end{proof}

\begin{proof}[Proof of Theorem \ref{thm: concentration a decroissant b borne} $(ii)$]
    We first prove, thanks to Lemma \ref{lem: concentration a decroissant b borne espace characteristics}, that $f$ converge to 0 
    vaguely. Indeed, for all $\varphi \in \mathcal{C}_c([0,+\infty))$,
    \[ \int_0^\infty \varphi(x)f(t,dx) = \int_0^\infty \varphi(X(t;0,x_0))f^{\rm in}(dx_0). \]
    Let $R>0$ such that $\textup{supp}(\varphi)\subset [0,R]$, then from Lemma \ref{lem: concentration a decroissant b borne espace characteristics} 
    there exists $t_R>0$ such that $X(t;x_0)>R$ for all $t\geq t_R$ and $x_0\in \Rp$. Hence,
    \[ \int_0^\infty \varphi(x)f(t,dx) = \int_0^\infty \varphi(X(t;0,x_0))f^{\rm in}(dx_0) \xrightarrow[t\to +\infty]{} 0. \]
    It remains to prove that $c$ goes to $\lambda/a_\infty$. Let $\eps>0$, since $a(x)\to a_\infty$, there exists $R>0$ such that
    \[ |a(x)-a_\infty|\leq \eps \text{ for all } x\geq R. \]
    Thus,
    \begin{align*}
        \left|\int_0^\infty a(x)f(t,dx)-a_\infty\right| 
        &\leq \int_0^R |a(x)-a_\infty|f(t,dx) + \int_R^\infty |a(x)-a_\infty|f(t,dx) \\
        &\leq 2\|a\|_\infty \int_0^R f(t,dx) + \eps
    \end{align*} 
    and since $f(t) \xrightharpoonup{} 0$ vaguely, this implies that
    \[ \lim_{t\to+\infty}\left|\int_0^\infty a(x)f(t,dx)-a_\infty\right| \leq \eps. \]
    and given the arbitrariness of $\eps$ we conclude that 
    \[ \int_0^\infty a(x)f(t,dx) \xrightarrow[t\to+\infty]{} a_\infty. \]
    This implies the convergence result on $c$. Indeed, let $z(t)=c(t)-\lambda/a_\infty$, then
    \[ z'(t) = -a_\infty z(t) - \left(\int_0^\infty a(x)f(t,dx)-a_\infty\right)c(t), \]
    and since $c$ is bounded the second term in the right-hand side goes to 0 as $t$ goes to infinity. This implies the desired result.
\end{proof}

\subsection{Case with \texorpdfstring{$a(x)=ax/(1+x)$ and $b(x)=bx/(1+x)$}{}} \label{sec: change behaviour concnetration shift}

In this subsection we consider a case where both $a(\cdot)$ and $b(\cdot)$ are increasing and bounded functions. We introduce the notation 
\[ \gamma(x) := \frac{x}{1+x}, \, a(x) = a\gamma(x), \, \text{ and } b(x) = b\gamma(x) \text{ for all } x\geq 0, \]
for some $a,b>0$. Let $\lambda\geq 0$, the system \eqref{eq: system} reads as follows:
\begin{equation}
    \begin{cases}
        \partial_t f(t,x) + \partial_x(\gamma(x)(ac(t)-b)f(t,x)) = 0, & t>0, \, x>0, \\
        \displaystyle c'(t) = \lambda - ac(t)\int_0^\infty \gamma(x) f(t,x)dx, & t>0.
    \end{cases}\label{eq: ab decreasing}
\end{equation}

Note that, since $\gamma$ is not singular in $x=0$, there is no need for boundary condition.

Before stating the theorem, we introduce some notations:
\[ A(t) := \int_0^t (ac(s)-b)ds \]
and the characteristics' equation
\[ X'(t;0,x_0) = \gamma(X(t;0,x_0))A'(t) \text{ with } X(0;0,x_0) = x_0 \text{ for all } x_0>0, \]
which leads to 
\[ X(t) + \log(X(t)) = x_0 + \log(x_0) + A(t), \]
that can be written, using $W_0$ the principal branch of the Lambert function, as
\[ X(t) = W_0\left(x_0e^{x_0}e^{A(t)}\right). \]
The solution to the transport equation can then be expressed in terms of the pushforward of the initial distribution by the characteristic flow. Consequently, for all $t\geq 0$, and for all $\varphi\in \mathcal{C}^0_b(\Rp)$, 
\[ \int_0^\infty \varphi(x)f(t,x)dx = \int_0^\infty \varphi(\Phi_{A(t)}(y))f^{\rm in}(y)dy \]
where $\Phi_s$ is defined as the function that satisfy
\[ \Phi_s(x) + \log(\Phi_s(x)) = x + \log(x) + s \text{ for } s\in \R. \]
Lastly, since $\Phi_s(x)$ is increasing in $s$, we define the increasing function
\[ G(s) := \int_0^\infty \gamma(\Phi_s(y))f^{\rm in}(y)dy, \]
and we note that $G$ satisfy $0\leq G(s) \leq 1$ when $\|f^{\rm in}\|_{\Lrm^1(\Rp)}=1$.

\begin{thm}
    Let $\lambda \geq 0$, $c^{\rm in} >0$ and 
    $f^{\rm in} \in \Lrm^1(\Rp,(1+x)dx)$ a non-negative function such that  $\|f^{\rm in}\|_{\Lrm^1(\Rp)}=1$. 
    Then the solution $(f,c)$ starting at $(f^{\rm in},c^{\rm in})$ satisfies
    \begin{enumerate}[label=(\roman*)]
        \item if $\lambda < b$, 
        then
        \begin{equation}
            \left\{
            \begin{aligned}
                &\lim_{t\to + \infty} c(t) = c_\infty, \\
                &\lim_{t\to +\infty} f(t,\cdot) = f_\infty \text{ \rm weakly in measure}
            \end{aligned}
            \right.
        \end{equation}
        where
        \[ c_\infty := \frac{b}{a} \text{ and } f_\infty := \Phi_{A_\infty\#}f^{\rm in} \text{ with } A_\infty := G^{-1}\left(\frac{\lambda}{b}\right). \]
        Moreover, if \,$\displaystyle 0<\lambda^2<4\frac{b^3}{a}\int_0^\infty \frac{x}{(1+x)^3}f_\infty(x)dx$, then the system exhibit a dumped oscillatory behaviour. 
        \item if $\lambda > b$, then
        \begin{equation}
            \left\{
            \begin{aligned}
                &\lim_{t\to + \infty} c(t) = c_\infty, \\
                & f(t) \xrightharpoonup{} 0 \quad  \text{\rm vaguely in}\;\;  (0,+\infty),
            \end{aligned}
            \right.
        \end{equation}
        where 
        \[ c_\infty := \frac{\lambda}{a}. \] 
    \end{enumerate}
    \label{thm: shift b borne}
\end{thm}

\begin{figure}
    \centering
    \includegraphics[width=0.97\textwidth]{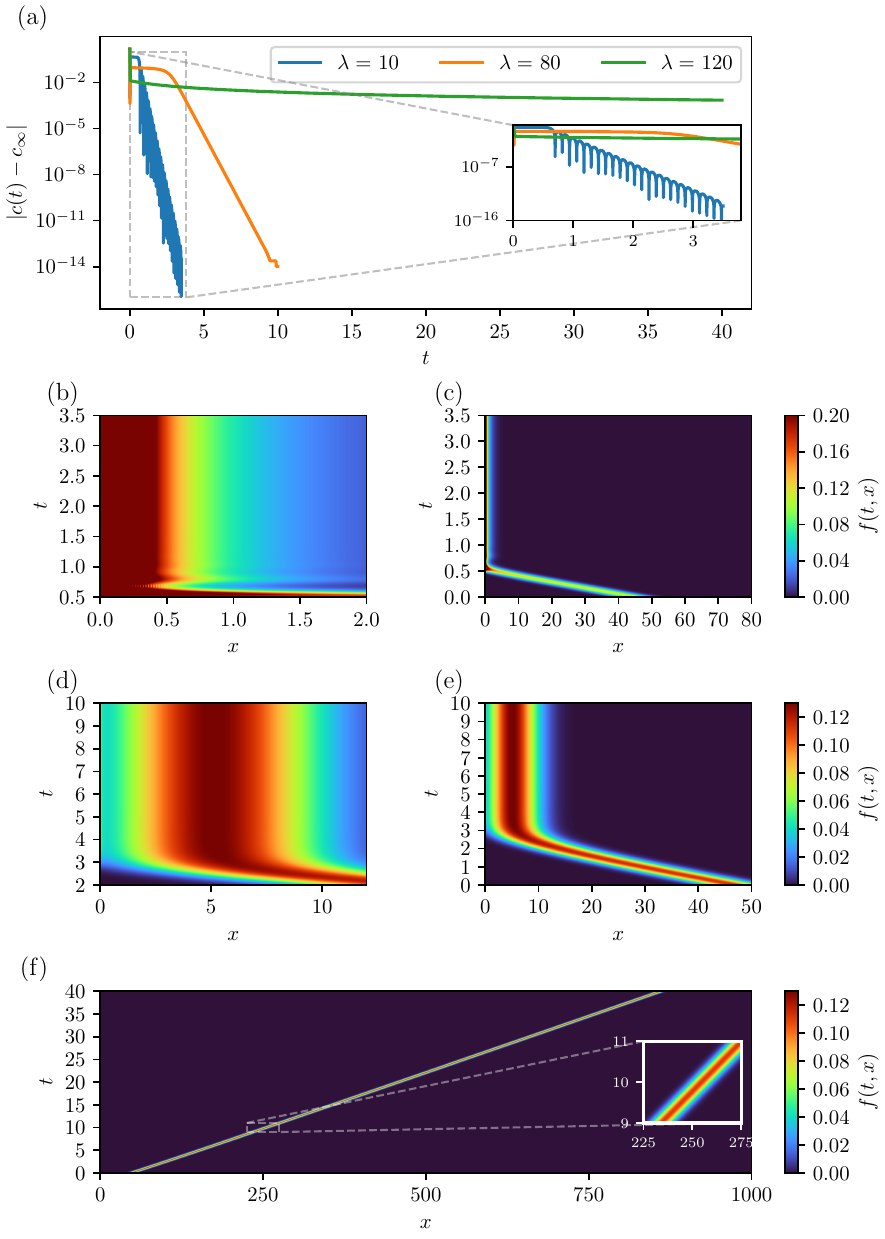}
    \caption{Illustration of Theorem \ref{thm: shift b borne} in all three regime. $a=200$, $b=100$. $(a)$ Convergence in $L^\infty$ norm of $c(t)$ towards its limit $c_\infty$ in log-scale for three different value of $\lambda$. $(\textrm{b--f})$ Heat map of the dynamical behaviour of the distribution $f(t,x)$. $\textrm{(b,c)}$ Oscillatory regime, $\lambda = 10$. $(\textrm{d,e})$ Non-oscillatory regime $\lambda=80$. $(\textrm{f})$ Escape regime, $\lambda=120$.}
    \label{fig: shift b borne}
\end{figure}

\begin{rmk}
    We illustrate Theorem \ref{thm: shift b borne} numerically in Figure \ref{fig: shift b borne}. In theses numerical simulations, all three regime appear.
\end{rmk}

As in Section \ref{sec: change behaviour concentration b bounded above}, the first part of Theorem \ref{thm: shift b borne} is quite similar to sections \ref{sec: shift simple} and \ref{sec: shift simple+}, if the injection rate is low enough, the long-time behaviour is as before, a shift and dilatation of the initial data. This part is not proven  below, we only highlight how the bound on $\lambda$, for the oscillatory regime, is obtained in Remark \ref{rmk: borne lambda oscillations}. Note that we are able to prove the results in sections \ref{sec: shift simple} and \ref{sec: shift simple+} because $\gamma\gamma'$ can be expressed in terms of $\gamma$.

The interesting part is that we retrieve the same behaviour as in Section \ref{sec: change behaviour concentration b bounded above} in the second part of Theorem \ref{thm: shift b borne}. If the injection rate is strong enough, then the distribution is pushed to infinity, we prove this part in what follows.

\begin{lem}
    Under hypotheses of Theorem \ref{thm: shift b borne} $(ii)$, we have
    \[ A(t) \xrightarrow[t\to+\infty]{} +\infty. \]
    \label{lem: shift b borne A to inf}
\end{lem}

\begin{proof}
    We introduce the notation $B(t) := A'(t)$, we obtain the following system
    \begin{equation*}
        \left\{
        \begin{aligned}
            B(t) &= A'(t) \\
            B'(t) &= a\left(\lambda - (B(t)+b)G(A(t)) \right) 
        \end{aligned}
        \right.
    \end{equation*}

    First, we prove that there exists $t_0\geq 0$, such that for all $t\geq t_0$, $B(t)> 0$. Indeed, suppose that for some values of $t$, $B(t)\leq 0$. Then $B(t)+b\leq b $ and so
    \[ B'(t) \geq a\left(\lambda-bG(A(t))\right) \geq a\left(\lambda-b\right) > 0.\]
    Therefore, there exists $t_0\geq 0$ such that $B(t_0)= 0$. At this point \( B'(t_0)\geq a(\lambda-b) >0, \) and so $B(t)>0$ for all sufficiently small $t>t_0$. Suppose that for some larger value of $t$, say $t_1$, we have $B(t_1)=0$, and let $t_1$ be the first such value. Then $B(t) > 0$ in $(t_0, t_1)$, $B(t_1)=0$, and \(B'(t_1)\Big\vert_{B(t_1)=0} = a(\lambda - bG(A(t_1))) > 0,\) which is clearly a contradiction, proving that $B(t)>0$ for all $t>t_0$.   

    We now prove that $A(t)$ diverges. Suppose there exists an increasing sequence $t_n\to +\infty$ such that $B(t_n)\downarrow 0$. Without loss of generality we can assume $t_n$ such that $B'(t_n) < 0$. But we have $B'(t_n) = a(\lambda -(B(t_n)+b)G(A(t_n))) > a(\lambda - (B(t_n)+b)) \to a(\lambda-b)>0,$ and so, for all $n$ large enough, $B'(t_n)$ must be positive. This contradiction proves that, fixing $t_1>t_0$ there exists $B_*>0$ such that, for all $t>t_1$, $B(t)>B_*$, and thus, from $A'(t) = B(t)>B_*$ we obtain, upon integration in $[t_1, t)$, $A(t) > (t-t_1)B_* + A(t_1) \to +\infty$ as $t\to +\infty.$
\end{proof}

\begin{proof}[Proof of Theorem \ref{thm: shift b borne} $(ii)$]
    From Lemma \ref{lem: shift b borne A to inf} and the regularity of $G$, we obtain that $G(A(t))\to 1$. Rewriting the equation on $c$, 
    \begin{align*}
        c'(t) &= \lambda - a c(t) \int_0^\infty \gamma(x)f(t,x)dx \\
        &= \lambda - a c(t)G(A(t))
    \end{align*}
    we obtain that $c(t)\to \lambda/a$. Moreover, from the characteristics' equation 
    \[ X(t;0,x_0)+\log(X(t;0,x_0)) = x_0 + \log(x_0)+A(t) \]
    and from Lemma \ref{lem: shift b borne A to inf}, we obtain that
    \[ X(t;0,x_0) \xrightarrow[t\to+\infty]{} +\infty \text{ for all } x_0>0, \]
    which implies from the pushforward formula, namely for all $\varphi \in C^0_b((0,\infty))$
    \[ \int_0^\infty \varphi(x)f(t,x)dx = \int_0^\infty \varphi(X(t;0,x_0))f^{\rm in}(x_0)dx_0 \]
    the desired convergence.
\end{proof}

\begin{rmk} \label{rmk: borne lambda oscillations}
    We linearise around the equilibrium, namely
    \[ A(t) = A_\infty + \alpha(t) \text{ and } B(t) = A'(t) = 0 + \beta(t) \]
    and also
    \[ G(A(t)) = G(A_\infty) + G'(A_\infty)\alpha(t) + o(\alpha). \]
    We obtain
    \begin{equation*}
        \left\{
        \begin{aligned}
            \alpha'(t) &= \beta(t) \\
            \beta'(t) &= -abG'(A_\infty)\alpha(t) - aG(A_\infty)\beta(t) + o(|\alpha|+|\beta|)
        \end{aligned}
        \right.
    \end{equation*}
    Since $G(A_\infty) = \lambda/b$, the characteristic polynomial of the linearised system is 
    \[ r^2 + \frac{ab}{\lambda}r + abG'(A_\infty) = 0, \]
    which roots are complex if, and only if, 
    \[ \lambda^2 < 4\frac{b^3}{a}G'(A_\infty) =  4\frac{b^3}{a}\int_0^\infty \frac{x}{(1+x)^3}f_\infty(x)dx.\]
\end{rmk}

\subsection{Case when \texorpdfstring{$a$ and $b$ are bounded and increasing}{}} \label{sec: change behaviour concentration a et b bounded above and below}

In this section, we assume
\begin{equation}
    0 < a(0) \leq a(x) \leq a_\infty < +\infty \text{ for all } x\in \Rp \text{ and increasing,}
    \label{eq: mass to infinity bounded coeffs hyp a}
\end{equation}
and
\begin{equation}
    0 < b(0) \leq b(x) \leq b_\infty < +\infty \text{ for all } x\in \Rp \text{ and increasing.}
    \label{eq: mass to infinity bounded coeffs hyp b}
\end{equation}

Let $\lambda\geq 0$, the system \eqref{eq: system} reads as follows:
\begin{equation}
    \left\{
    \begin{aligned}
        &\partial_t f(t,x) + \partial_x((a(x)c(t)-b(x))f(t,x)) = 0,  & t>0, \, x>0, \\
        &(a(0)c(t)-b(0))f(t,0)\1_{\{a(0)c(t)-b(0)\geq 0\}} = 0, & t>0, \\
        &c'(t) = \lambda - \left(\int_0^\infty a(x)f(t,x)dx\right)c(t), & t>0.
    \end{aligned}
    \right.
    \label{eq: mass to infinity bounded coeffs equations}
\end{equation}

\begin{thm}
    Let $\lambda \geq 0$, $c^{\rm in} >0$ and 
    $f^{\rm in} \in \Lrm^1(\Rp,(1+x)dx)$ a non-negative function such that  $\|f^{\rm in}\|_{\Lrm^1(\Rp)}=1$. 
    If
    \begin{equation}
        \int_0^\infty x^2f^{\rm in}(x)dx < +\infty,
    \end{equation}
    and $\lambda > b_\infty \frac{a_\infty}{a(0)} \geq b_\infty$ and $c^{\rm in} \geq \frac{b(0)}{a(0)}$ then, the solution $(f,c)$  to \eqref{eq: mass to infinity bounded coeffs equations} starting at $(f^{\rm in},c^{\rm in})$ satisfy, as $t\to +\infty$,
    \begin{equation}
        \left\{
        \begin{aligned}
            &c(t) \longrightarrow c_\infty, \\
            & f(t,\cdot) \xrightharpoonup{} 0\quad \text{\rm vaguely },
        \end{aligned}
        \right.
    \end{equation}
    where 
    \[ c_\infty := \lim_{x\to +\infty} \frac{\lambda}{a(x)} = \frac{\lambda}{a_\infty}. \] 
    \label{thm: mass to infinity bounded coeffs equations}
\end{thm}

The conditions imposed on $\lambda$ and $c^{\rm in}$ are technical assumptions arising from our proof. We do not expect the qualitative behaviour to change when these assumptions are removed, although the limiting value $c_\infty$ may be different. In particular, for sufficiently small $\lambda$, the total mass of the distribution may no longer be preserved, which can lead to a different value of $c_\infty$. Nevertheless, the remaining mass is still expected to escape to infinity. This is in sharp contrast with the concentration regime, where the mass concentrates at a finite size.

\begin{lem}
    Under hypotheses of Theorem \ref{thm: mass to infinity bounded coeffs equations}, $c(t)\geq b(0)/a(0)$ for all $t\geq 0$.
    \label{lem: mass to infinity bounded coeffs lemme borne inf c}
\end{lem}

\begin{proof}
    Let $t\geq 0$, we have
    \begin{align*}
        \frac{d}{dt}\left(c(t)-\frac{b(0)}{a(0)}\right) 
        &= \lambda - \left(\int_0^\infty a(x)f(t,x)dx\right)\left(c(t)-\frac{b(0)}{a(0)}\right) - \frac{b(0)}{a(0)}\int_0^\infty a(x)f(t,x)dx.
    \end{align*}
    However, since
    \[ \frac{d}{dt}\int_0^\infty f(t,x)dx = (a(0)c(t)-b(0))f(t,0) \leq 0 \]
    we have that $\int_0^\infty f(t,x)dx \leq 1$, hence from \eqref{eq: mass to infinity bounded coeffs hyp a}, we obtain
    \[ \int_0^\infty a(x)f(t,x)dx \leq a_\infty \int_0^\infty f(t,x)dx \leq a_\infty. \]
    Thus,
    \begin{align*}
        \frac{d}{dt}\left(c(t)-\frac{b(0)}{a(0)}\right) 
        &\geq \lambda - \left(\int_0^\infty a(x)f(t,x)dx\right)\left(c(t)-\frac{b(0)}{a(0)}\right) - \frac{b(0)}{a(0)}a_\infty.
    \end{align*}
    From the hypotheses $\lambda>b_\infty\frac{a_\infty}{a(0)}$ and $c^{\text{\rm in}}\geq \frac{b(0)}{a(0)}$ in Theorem \ref{thm: mass to infinity bounded coeffs equations}, we obtain
    \[ c(t)-\frac{b(0)}{a(0)} 
    \geq \left(c^{\text{\rm in}}-\frac{b(0)}{a(0)}\right)\exp\left(-\int_0^t\int_0^\infty a(x)f(s,x)dxds\right) \geq 0. \]
\end{proof}

\begin{lem}
    Under the same hypotheses of Theorem \ref{thm: mass to infinity bounded coeffs equations}, 
we have
    \[ \liminf_{t\to +\infty} c(t) \geq \frac{\lambda}{a_\infty}. \]
    \label{lem: mass to infinity bounded coeffs lemme liminf c}
\end{lem}

\begin{proof}
    From Lemma \ref{lem: mass to infinity bounded coeffs lemme borne inf c}, we have that 
    \[ \frac{d}{dt}\int_0^\infty f(t,x)dx = (a(0)c(t)-b(0))f(t,0) = 0. \]
    Therefore,
    \[ c'(t) = \lambda - \left(\int_0^\infty a(x)f(t,x)dx\right)c(t) \geq \lambda - a_\infty c(t) \]
    which implies the desired result using the comparison's principle.
\end{proof}

\begin{lem}
    Under the same hypotheses  of Theorem \ref{thm: mass to infinity bounded coeffs equations}, the characteristics escape to infinity, i.e.
    \[ X(t;0,x_0) \xrightarrow[t\to+\infty]{} +\infty \text{ for all } x_0 \geq 0. \]
    \label{lem: mass to infinity bounded coeffs lemme characteristics}
\end{lem}

\begin{proof}
    Since $a$ and $b$ are non-decreasing, for all $x\in\Rp$ we have 
    \( a(x)c(t)-b(x) \geq a(0)c(t)-b_\infty. \)
    Then, from Lemma \ref{lem: mass to infinity bounded coeffs lemme liminf c}, we obtain
    \[ \liminf_{t\to+\infty} \inf_{x\in\Rp} a(x)c(t)-b(x) \geq a(0)\frac{\lambda}{a_\infty} - b_\infty.\]
    From the hypotheses of Theorem \ref{thm: mass to infinity bounded coeffs equations},  $a(0)\frac{\lambda}{a_\infty} - b_\infty > 0$. Combining the two previous inequalities with the equation for the characteristics,
    \[ X'(t;0,x_0) = a(X(t;0,x_0))c(t)-b(X(t;0,x_0)), \]
    we obtain the desired result.
\end{proof}

\begin{proof}[Proof of Theorem \ref{thm: mass to infinity bounded coeffs equations}]
    From Lemma \ref{lem: mass to infinity bounded coeffs lemme characteristics}, and the equality
    \[ \int_0^\infty \varphi(x)f(t,x)dx = \int_0^\infty \varphi(X(t;0,x_0))f^{\rm in}(x_0)dx_0 
    \text{ for all } \varphi\in \mathcal{C}_c(\Rp), \]
    we obtain that $f$ converge to 0 vaguely in measure. It remains to prove that $c$ goes to $\lambda/a_\infty$. Observing that
    \[ c'(t) = \lambda - \left(\int_0^\infty a(x)f(t,x)dx\right)c(t) \leq \lambda - a(0)c(t), \]
    we obtain that $c$ is uniformly bounded, thus it is sufficient to prove that $\int_0^\infty a(x)f(t,x)dx \to a_\infty$.
    Let $\eps>0$, since $a(x)\to a_\infty$, there exists $R>0$ such that
    \[ |a(x)-a_\infty|\leq \eps \text{ for all } x\geq R. \]
    Thus,
    \begin{align*}
        \left|\int_0^\infty a(x)f(t,dx)-a_\infty\right| 
        &\leq \int_0^R |a(x)-a_\infty|f(t,dx) + \int_R^\infty |a(x)-a_\infty|f(t,dx) \\
        &\leq 2\|a\|_\infty \int_0^R f(t,dx) + \eps
    \end{align*} 
    and since $f(t) \xrightharpoonup{} 0$ vaguely, this implies that
    \[ \lim_{t\to+\infty}\left|\int_0^\infty a(x)f(t,dx)-a_\infty\right| \leq \eps. \]
    Given the arbitrariness of $\eps$ we conclude that
    \[ \int_0^\infty a(x)f(t,dx) \xrightarrow[t\to+\infty]{} a_\infty. \]
\end{proof}

\subsection{Case with \texorpdfstring{$a(x)=1$ and $b(x)=x+b$}{}} 
\label{sec: change behaviour concentration b bounded below}

We consider the following equations, with the quasi-stationary assumption for the evolution of the monomer concentration $c(t)$:
\begin{subnumcases}{\label{eq: quasistat}} 
    \partial_t f(t,x) + \partial_x((c(t)-b(x))f(t,x)) = 0 & $t>0$, \, $x>0$, \label{eq: quasistat edp}\\
    (c(t)-b(0))f(t,0)\1_{\{c(t)\geq b(0)\}} = 0 & $t>0$, \label{eq: quasistat bc}\\
    \displaystyle c(t) = \lambda \left(\int_0^\infty f(t,x)dx\right)^{-1} & $t>0$, \label{eq: quasistat eq c}
\end{subnumcases}
where  $b(x) = x + b,$ for all $x\geq 0$ and some fixed $b>0$.

The goal of this case is to highlight what happens when $b(\cdot)$ is bounded from below and $\lambda$ is
smaller than that bound, this is the other possibility in which the equation $b(x)=\lambda$ does not have a solution. The second part of Theorem \ref{thm: concentration a=1 b borne below} illustrates it on this example.

\begin{thm}
    Let $\lambda \geq 0$, $c^{\rm in} >0$ and $f^{\rm in} \in \Lrm^1(\Rp,(1+x)dx)$ a non-negative function such that  $\|f^{\rm in}\|_{\Lrm^1(\Rp)}=1$. If
    \begin{equation}
        \int_0^\infty x^2f^{\rm in}(x)dx < +\infty,
    \end{equation}
    then, the solution $(f,c)$ to \eqref{eq: quasistat} starting at $(f^{\rm in},c^{\rm in})$ satisfies
    \begin{enumerate}
        \item if $\lambda > b$, then
        \begin{equation}
            \left\{
            \begin{aligned}
                &\lim_{t\to + \infty} c(t) = c_\infty, \\
                &\lim_{t\to +\infty} W_1(f(t,\cdot),\delta_{x_\infty}) = 0
            \end{aligned}
            \right.
        \end{equation}
        where
        \[ x_\infty := b^{-1}(\lambda) \,=\lambda-b \text{ and } c_\infty := \phi(x_\infty) = \lambda, \] 
        \item if $\lambda<b$ and $f^{\rm in}\in \mathcal{C}_b(\Rp)$, then
        \begin{equation}
            \left\{
            \begin{aligned}
                &\lim_{t\to + \infty} c(t) = b, \\
                & f(t, \,\cdot\,) \xrightarrow[t\to+\infty]{} \frac{\lambda}{b}\delta_0 \quad\text{\rm weakly in measure}.
            \end{aligned}
            \right.
        \end{equation}
    \end{enumerate}
    \label{thm: concentration a=1 b borne below}
\end{thm}

The first part of Theorem \ref{thm: concentration a=1 b borne below} follows exactly as in Section \ref{sec: a=1 b=xbeta}. We therefore focus here on the second part of the theorem. At the end of the section, we discuss the role of the regularity assumption on the initial data in this second case. We also briefly discuss what changes when working with the original system, in which $c$ is governed by an ODE rather than by the quasi-stationary approximation.

\begin{proof}
    We prove the case when $\lambda<b(0)=b$. Let $r_0\geq 0$ such that $\textup{supp}(f^{\rm in}) \subset [r_0,+\infty)$. From \eqref{eq: quasistat bc}, we have
    \begin{equation}
        \frac{d}{dt}\int_0^\infty f(t,x)dx = (c(t)-b)f(t,0) \leq 0. \label{inequality of integral}
    \end{equation}
    Since initially, $\int_0^\infty f^{\rm in}(x)dx = 1$ then $c^{\rm in} = \lambda < b$, thus as long as  $0\not\in\text{\rm supp}f(t,\cdot)$ the integral of $f$ is preserved. We note that, because the flux $v(c,x) = c(t)-b(x) = c(t) - x- b$ is regular near 0, we cannot have an accumulation of characteristics near 0 in finite time which could break the preservation of the value of the integral of $f$. 
    We denote $t_0\geq 0$ the time when $X(t_0; 0, r_0)=0$, i.e. when the first characteristics initially non-zero touches the boundary. 

    For all $t\leq t_0$, $c(t) = \lambda < b$ and thus
    \[ X'(t;0,x_0) = c(t) - X(t;0,x_0) - b = -X(t;0,x_0) + \underbrace{\lambda-b}_{<0}. \]
    Hence,
    \begin{align*}
        X(t;0,x_0) = x_0e^{-t} + (\lambda-b)(1-e^{-t})\quad \text{ for all }\, t\leq t_0.
    \end{align*}
    We can then compute the time $t_0$ as follows:
    \[ X(t;0,r_0) = 0 \iff t = \ln\left(\frac{r_0+b-\lambda}{b-\lambda}\right) =: t_0. \]
    Note that $t_0=0$ when $r_0=0$. Then, for $t\geq t_0$ the integral of $f$ is not preserved since characteristics are leaving $\Rp^2$ at the boundary $\{x=0\}$. We thus have the inequality \eqref{inequality of integral}, and so, denoting $M_0(t) := \int_0^\infty f(t,x)dx$ and observing that the equation for $c(\cdot)$ in \eqref{eq: quasistat} can be written as $c(t)= \frac{\lambda}{M_0(t)}$ we have: 
    \begin{enumerate}
        \item if $M_0(t) \leq \frac{\lambda}{b}$ then $\frac{\lambda}{M_0(t)} - b \geq 0,$ which leads to $M_0'(t) = 0,$ from the boundary condition in \eqref{inequality of integral},
        \item if $M_0(t) > \frac{\lambda}{b}$ then $\frac{\lambda}{M_0(t)} - b < 0,$ so $\bigl(\frac{\lambda}{M_0(t)} - b\bigr)f(t, 0) \leq 0$, and hence $M_0'(t)\leq 0$.
    \end{enumerate}
    Moreover, since $f^{\rm in}$ is continuous, $x\mapsto X(t;0,x)$ is also continuous and therefore $t\mapsto M_0(t)$ is continuous. This means that initially $M_0^{\rm in}=1$, it remains constant up to $t=t_0$ and then start to decrease continuously. It continues to decrease up to the time $t_1\geq t_0$ where either 
    \begin{equation}
        c(t_1)=b\;\; \text{ or }\;\; M_0(t_1)= \frac{\lambda}{b},  
        \label{eq: concentration a=1 b borne below time t_1}
    \end{equation}
    which is the same here. Then $v(c(t_1),x) = c(t_1)-b(x) = c(t_1)-x-b = -x,$ which means that the characteristics are no longer leaving and from the equation on $M_0$, we have
    \[ M_0(t) = \frac{\lambda}{b}\;\;  \text{ and }\;\;  c(t) = b \;\; \text{ for all } t\geq t_1. \]
    Hence, for all $t\geq t_1$,
    \[ X'(t;t_1,x_1) = c(t) - b(X(t;t_1,x_1)) = -X(t;t_1,x_1) \]
    which implies that
    \[ X(t;t_1,x_1) = x_1e^{-(t-t_1)},\;\;  \text{ for all } \;\; t\geq t_1. \]

    If $t_1=+\infty$, then $M_0(t) \to \lambda/b$ and for all $t\geq t_0$
    \[ X'(t;t_0,x_0) = -X(t;t_0,x_0) + \underbrace{\frac{\lambda}{M_0(t)}-b}_{\xrightarrow[t\to+\infty]{}0}, \]
    which implies that 
    \[ X(t;t_0,x_0) \to 0 \text{ for all } t\geq t_0, \ x_0\geq 0.\]

    Finally, from the pushforward identity
    \[ \int_0^\infty \varphi(x)f(t,dx) = \int_0^\infty \varphi(X(t;0,x_0))f^{\rm in}(dx_0)  \text{ for all } \varphi\in \mathcal{C}_b(\Rp), \]
    we obtained the desired result.
\end{proof}

\begin{rmk}
    What happens if the initial data is not continuous? We answer this question through an enlightening example.
    Take $f^{\rm in} = \frac{1}{2}\delta_{1} + \frac{1}{2}\delta_{10}$, $\lambda = 1.5$ and $b=2$. Then, following 
    the above proof, there exists a time $t_0\geq 0$ such that the first Dirac mass reaches the boundary $\{x=0\}$. 
    Note that since $f^{\rm in}$ is not continuous then $x\mapsto X(t;0,x)$ is not either, implying that $t\mapsto M_0(t)$ 
    is also not. Therefore, at time $t_0$ the flux $v(t_0,0)<0$ which means that the first Dirac mass leaves the system, 
    thus $M_0(t_0)$ jumps from 1 to $1/2$, and $c(t_0)$ jumps from $\lambda<b$ to $2\lambda>b$. 
    
    Hence, for all $t\geq t_0$, $v(t,0)\geq 0$ and therefore $M_0(t)=1/2$. Since $c(t)=2\lambda\geq b$ for all $t\geq t_0$, we 
    now have a solution $x_\ast = 2\lambda-b > 0$ to 
    \[ v(t,x) = 0 \iff b(x) = x+b = c(t) = 2\lambda. \]
    Thus, for all $t\geq t_0$,
    \[ X'(t;t_0,x_0) = -X(t; t_0, x_0) + (2\lambda-b), \]
    hence
    \[ X(t;t_0,x_0) = x_0e^{-t} + (2\lambda-b)(1-e^{-t}). \]
    This implies that 
    \[ f(t) \xrightharpoonup{} \frac{1}{2}\delta_{x_\ast} \;\;\text{ and }\;\; c(t) \to 2b. \]
    While the evolution takes place we ``switch'' case and obtain a concentration at some positive $x_\ast$.

    We mention that if $f^{\rm in} = \delta_{\tilde x}$ for some $\tilde x>0$ then the whole Dirac mass would escape and the limit 
    would be 
    \[ f(t) \xrightharpoonup{} 0\;\; \text{ and }\;\; c(t) \to +\infty. \]
\end{rmk}

\begin{rmk}
    What happens with the original system, meaning the system with the ODE for the evolution of $c(\cdot)$ instead of the quasi-stationary approach? The difficult part comes from identifying the time $t_1\geq 0$ from \eqref{eq: concentration a=1 b borne below time t_1}. Indeed, the long-time behaviour of the solution will depend on what gets first to this equality. If $M_0(t_1) = \lambda/b$ then we expect a similar behaviour as in the quasi-stationary approach. If $c(t_1)=b$, then we expect $f(t)\xrightharpoonup{} M_0(t_1)\delta_0$. Hence, the long-time behaviour depends heavily on the initial data $(f^{\rm in},c^{\rm in})$.
\end{rmk}

\section{Different boundary condition: nucleation} \label{secIV: nucleation}

The purpose of this short section is to highlight the change of behaviour of the solution when we add nucleation as a boundary condition, as showed for different models, \emph{e.g.} \cite{calvo_doumic_perthame_long-time_2018} and \cite{calvo_hingant_yvinec_long-time_2024}. For this purpose, we consider rather simple coefficients, namely $a(x)=1$ and $b(x)=x$.

Let $\lambda \geq 0$, we consider the case with nucleation as follows:
\begin{equation}
    \begin{cases}
        \partial_t f(t,x) + \partial_x((c(t)-x)f(t,x)) = 0, & t>0, \, x>0, \\
        c(t)f(t,0) = c(t)^{i_0}, & t>0, \\
        \displaystyle c'(t) = \lambda - c(t)\int_0^\infty f(t,x)dx, & t>0,
    \end{cases}\label{eq: system section 5}
\end{equation}
with $i_0 \in \mathbb{N}^\ast$.

\begin{thm}
    Let $\lambda\geq 0$, $c^{\rm in}>0$ and $f^{\rm in} \in \Lrm^1(\Rp,(1+x)dx)$ a non-negative function such that 
    $\|f^{\rm in}\|_{\Lrm^1(\Rp)}=1$. If 
    \begin{equation*}
        \int_0^\infty x^2 f^{\rm in}(x)dx < +\infty,
    \end{equation*}
    then, the solution $(f,c)$ to \eqref{eq: system section 5}, starting at $(f^{\rm in},c^{\rm in}),$ satisfies
    \begin{equation}
        \left\{
        \begin{aligned}
            & \lim\limits_{t\to +\infty} \int_0^\infty f(t,x)dx = +\infty, \ \ \lim\limits_{t\to +\infty} c(t) = 0, \\
            & \lim\limits_{t\to +\infty} xf(t,x) = \lambda \delta_0(x) \quad\text{ weakly in measure}. 
        \end{aligned}
        \right.
    \end{equation}
    Moreover,
    \begin{equation*}
        \lim_{t\to+\infty} \frac{\int_0^\infty f(t,x)dx}{t^{1/(i_0+1)}} = (1+i_0)^{1/(i_0+1)}\lambda^{i_0/(i_0+1)} 
      \;\;  \text{ and } \;\; \lim_{t\to+\infty} c(t)t^{1/(i_0+1)} = \left(\frac{\lambda}{i_0+1}\right)^{1/(i_0+1)}.
    \end{equation*}
    \label{thm: nucleation concentration simple}
\end{thm}

Since $c(t)>0$, the nucleation reaction permanently increase the total number of polymers, which increases to infinity, 
but unlike Lifshitz-Slyozov system, the mass is not constrained. However, the same long-time behaviour appears, which 
means that the nucleation reaction is somehow more important than the injection and irreversible fragmentation. 

The proof relies on proving that $c$ goes to $0$ and the right limits on the zeroth, first and second moments of $f$, 
it follows the idea of \cite[Theorem 1.2]{calvo_doumic_perthame_long-time_2018}.

\begin{lem}
    Under hypotheses of Theorem \ref{thm: nucleation concentration simple} we have $c(t)\to 0$.
    \label{lem: nucleation concentration simple c to 0}
\end{lem}

\begin{proof}
    We start by integrating over $\Rp$ the first equation in \eqref{eq: system section 5} and using the nucleation condition (the second equation in \eqref{eq: system section 5}) to obtain
    \[ \frac{d}{dt}\int_0^\infty f(t,x)dx = c(t)f(t,0) = c(t)^{i_0}, \]
    and thus
    \begin{equation}
        \int_0^\infty f(t,x)dx = 1 + \int_0^t c(s)^{i_0}ds. \label{eq: Integral of f}
    \end{equation}
    We may then rewrite the equation for $c(t)$ as $c'(t) = \lambda - c(t)\bigl(1 + \int_0^t c(s)^{i_0}ds\bigr)$, and introducing $z(t) = 1 + \int_0^t c(s)^{i_0}ds$, we obtain the equivalent system
    \begin{equation}
        \left\{
        \begin{aligned}
            c'(t) &= \lambda - z(t)c(t), \\
            z'(t) &= c(t)^{i_0}.
        \end{aligned}
        \right.\label{eq: cz system}
    \end{equation}
    We start by noting that $\Rp^2$ is a positive invariant set for the flow generated by \eqref{eq: cz system}. We also point out that, from $z(0)=1$ and the non-negativity of $c(t)$, we conclude that this system preserves $z(t)\geq 1$ and substituting this bound in the first equation in \eqref{eq: cz system} and multiplying the resulting inequality by the integrating factor $e^t$ we obtain a uniform-in-time upper bound on $c(t)$.

    First, we observe that, by \eqref{eq: cz system} and the non-negativity of $c(\cdot)$, the function $z(\cdot)$ is monotonic increasing, and hence convergent. We claim that
    \begin{equation}
        \lim_{t\to+\infty}z(t) = 1 + \int_0^\infty c(s)^{i_0}ds = +\infty,\label{eq: infinite integral}
    \end{equation}
    for otherwise, $z(t)\to z_\infty < +\infty$ and therefore, by the first equation in \eqref{eq: cz system}, $c(t)\to \lambda/z_\infty$ which, in turn, implies that the integral in \eqref{eq: infinite integral}, and hence the limit of $z(t)$ at $t\to+\infty$, is infinite, thus contradiction the assumption that $z_\infty <+ \infty.$
    The limit \eqref{eq: infinite integral} implies that $c(t)\to 0.$ In fact, it is clear from the phase portrait of \eqref{eq: cz system} that all of its orbits will eventually enter the set $U:=\{(c,z)\in\Rp^2: cz > \lambda\}$, and so $c(t)$ is monotonic decreasing for all sufficiently large $t$. Suppose it does not converge to $0$. Then, there exists $c_\infty>0$ such that $c\to c_\infty$ as $t\to +\infty$; but then $\lim_{t\to+\infty}c'(t) = \lambda - \lim_{t\to+\infty}z(t)c(t) = -\infty$ and this contradicts the fact that $c(t)$ is positive for all $t>0.$
\end{proof}

\begin{lem}
    Under the hypotheses of Theorem \ref{thm: nucleation concentration simple} we have $\int_0^\infty xf(t,x)dx \to \lambda$
as $t\to +\infty.$
    \label{lem: nucleation concentration simple M1 to lambda}\label{lemma cz}
\end{lem}

\begin{proof}
    From
    \[ \frac{d}{dt}\int_0^\infty xf(t,x)dx = -\int_0^\infty xf(t,x)dx + c(t)z(t), \]
    it is sufficient to prove that $c(t)z(t)\to \lambda$.
    Let $r(t):=c(t)z(t)-\lambda$. From \eqref{eq: cz system} we have
    \[ r'(t) + z(t)r(t) = c(t)^{i_0+1}. \]
    Multiplying this equation by the integrating factor $\exp(\int_0^tz(s)ds)$ and using the knowledge that $c(t)\to 0$ and $z(t)\to +\infty$ when $t\to+\infty$ we conclude that $r(t)\to 0$ as $t\to+\infty$, as we wanted.
\end{proof}

\begin{lem}
    Under the hypotheses of Theorem \ref{thm: nucleation concentration simple} we have $\int_0^\infty x^2f(t,x)dx \to 0$.
    \label{lem: nucleation concentration simple M2 to 0}
\end{lem}

\begin{proof}
    The proof is straightforward from
    \[ \frac{d}{dt}\int_0^\infty x^2f(t,x)dx = 2c(t)\int_0^\infty xf(t,x)dx - 2\int_0^\infty x^2f(t,x)dx, \]
    using a variant of Gr\"onwall's lemma, see \cite[Lemma 2.4]{calvo_doumic_perthame_long-time_2018}, Lemma 
    \ref{lem: nucleation concentration simple c to 0} and Lemma \ref{lem: nucleation concentration simple M1 to lambda}.
\end{proof}

\begin{lem}
    Under the hypotheses of Theorem \ref{thm: nucleation concentration simple} we have 
    \[ \lim_{t\to+\infty} \left(\int_0^\infty f(t,x)dx\right)c(t) = \lambda. \]
    \label{lem: nucleation concentration simple c*M0 to lambda}
\end{lem}

\begin{proof}
    The proof is straightforward from \eqref{eq: Integral of f}, \eqref{eq: infinite integral} and the proof of Lemma~\ref{lemma cz}.
\end{proof}

\begin{lem}
    Under hypotheses of Theorem \ref{thm: nucleation concentration simple} we have
    \[ \lim_{t\to+\infty} \frac{\int_0^\infty f(t,x)dx}{t^{1/(i_0+1)}} = (1+i_0)^{1/(i_0+1)}\lambda^{i_0/(i_0+1)}. \]
\end{lem}

\begin{proof}
    Let $\eps >0$, from Lemma \ref{lem: nucleation concentration simple c*M0 to lambda} there exists $T>0$ such that
    \[ \left|c(t)M_0(t) - \lambda \right| \leq \eps, ~~ \forall t\geq T, \]
    where $M_0(t) = \int_0^\infty f(t,x)dx$. We now decompose
    \[ \frac{d}{dt}M_0(t) = c(t)^{i_0}\1_{(0,T)} + \frac{1}{M_0(t)^{i_0}}c(t)^{i_0}M_0(t)^{i_0}\1_{(T,+\infty)},  \]
    so that
    \begin{equation*}
        c(t)^{i_0}\1_{(0,T)} + \frac{(\lambda-\eps)^{i_0}}{M_0(t)^{i_0}}\1_{(T,+\infty)} < \frac{d}{dt}M_0(t) <
        c(t)^{i_0}\1_{(0,T)} + \frac{(\lambda+\eps)^{i_0}}{M_0(t)^{i_0}}\1_{(T,+\infty)}.
    \end{equation*}
    Then, multiplying by $(1+i_0)M_0(t)^{i_0}$ and integrating in time on $(T,t)$, 
    \[ M_0(T)^{i_0+1} + (1+i_0)(t-T)(\lambda-\eps)^{i_0} < M_0(t)^{i_0+1} < M_0(T)^{i_0+1} + (1+i_0)(t-T)(\lambda+\eps)^{i_0}. \]
    Since $\eps$ is arbitrary small, we obtain 
    \[ \lim_{t\to+\infty} \frac{\int_0^\infty f(t,x)dx}{t^{1/(i_0+1)}} = (1+i_0)^{1/(i_0+1)}\lambda^{i_0/(i_0+1)}, \]
    which implies, using Lemma \ref{lem: nucleation concentration simple c*M0 to lambda}, that
    \[ \lim_{t\to+\infty} c(t)t^{1/(i_0+1)} = \left(\frac{\lambda}{i_0+1}\right)^{1/(i_0+1)}. \]
\end{proof}

\begin{proof}[Proof of Theorem \ref{thm: nucleation concentration simple}]
    It remains to prove the weak convergence in measure. Lemma \ref{lem: nucleation concentration simple M2 to 0} together 
    with Lemma \ref{lem: nucleation concentration simple M1 to lambda} implies the weak convergence of $xf(t,x)$ towards 
    $\lambda \delta_0$: let $\phi \in \mathcal{C}_b^1(\Rp)$ a test function, we have
    \begin{align*}
        \left| \int_0^\infty (xf(t,x)-\lambda \delta_0(x))\phi(x)dx \right|
        &\leq \int_0^\infty xf(t,x)|\phi(x)-\phi(0)|dx + |\phi(0)|\left|\lambda - \int_0^\infty xf(t,x)dx \right|.
    \end{align*}
    The second term in the right-hand side converges to 0 from Lemma \ref{lem: nucleation concentration simple M1 to lambda}, 
    and for any $\eps>0$, we have
    \begin{align*}
        \int_0^\infty xf(t,x)|\phi(x)-\phi(0)|dx
        &\leq \int_\eps^\infty xf(t,x)|\phi(x)-\phi(0)|dx + \int_0^\eps xf(t,x)|\phi(x)-\phi(0)|dx \\
        &\leq \frac{2}{\eps}\|\phi\|_\infty \int_0^\infty x^2f(t,x)dx + \|\phi'\|_\infty \int_0^\infty x^2f(t,x)dx,
    \end{align*}
    which, in turn, converges to 0 from Lemma \ref{lem: nucleation concentration simple M2 to 0}.
\end{proof}

\section*{Acknowledgement}

FPdC was partially supported by FCT/Portugal and the Recovery and Resilience Plan (PRR) through projects 
UID/04561/2025 (DOI: 10. 54499/UID/04561/2025),
UID/PRR/04561/2025 (DOI: 10.54499/UID/PRR/04561/2025),
UID/04459/2025 (DOI: 10.54499/UID/04459/2025) and
UID/PRR/04459/2025 (DOI:10.54499/UID/PRR/04459/2025).

\printbibliography


\newpage

\end{document}